\documentclass[a4paper,10pt]{amsart}
\usepackage{amsmath}
\usepackage{amssymb,color}
\usepackage{microtype}
\usepackage[colorlinks]{hyperref}
\definecolor{linkblue}{RGB}{1,1,190}
\definecolor{citered}{RGB}{190,1,1}
\hypersetup{linkcolor=linkblue,urlcolor=linkblue,citecolor=citered}

\theoremstyle{plain}
\newtheorem{theorem}{\bf Theorem}[section]
\newtheorem{proposition}[theorem]{\bf Proposition}
\newtheorem{lemma}[theorem]{\bf Lemma}
\newtheorem{corollary}[theorem]{\bf Corollary}
\newtheorem{conjecture}[theorem]{\bf Conjecture}

\theoremstyle{definition}

\newtheorem{remark}[theorem]{\bf Remark}

\numberwithin{equation}{section}

\thanks{}

\begin{document}

\title{On products of atoms III: Groups of the form $C_2^{r} \oplus C_{2n}$}

\author{Alfred Geroldinger}

\address{Institute for Mathematics and Scientific Computing, University of Graz, NAWI Graz, Heinrichstraße 36, 8010 Graz, Austria}
\email{alfred.geroldinger@uni-graz.at}

\author{Sávio Ribas}

\address{Departamento de Matemática, Universidade Federal de Ouro Preto, Ouro Preto, MG, 35402-136, Brazil}
\email{savio.ribas@ufop.edu.br}

\begin{abstract}
	Let $H$ be a Krull monoid with finite class group $G$ (with $|G| \ge 3$) such that every class contains a prime divisor, and denote the Davenport constant of $G$ by $\mathsf{D}(G)$. For every $k \in \mathbb{N}$, the $k$-th elasticity $\rho_k(H)$ is the supremum of all factorization lengths into atoms admitting a factorization into $k$ atoms. It is known that $\rho_{2k+1}(H) \le k\,\mathsf{D}(G) + \lfloor \mathsf{D}(G)/2 \rfloor$, and for broad classes of Krull monoids equality holds for all sufficiently large $k \ge k^*$.
	
	In this paper, we investigate $\rho_{2k+1}(H)$ and the threshold $k^*$ for groups of the form $G = C_2^{r} \oplus C_{2n}$, where $n \ge 2$. First, using explicit constructions, the Merging Lemma, and an inductive $C_2^2$-lifting technique, we prove that, if $n=2$, then $\rho_{2k+1}(H) = k\,\mathsf{D}(G) + \left\lfloor \frac{\mathsf{D}(G)}{2} \right\rfloor$ for every $r, k \ge 1$.
	
	Second, we introduce a streamlined reduction via character sums and discrete Fourier inversion on $G/G[2] \cong \mathbb{Z}/n\mathbb{Z}$ to show that the upper bound is not attained at $k = 1$ when $n \ge 3$. 
	
	As a final result, we disprove a conjecture asserting that, for every $k \ge 1$, the target upper bound on $\rho_{2k+1}(H)$ is not attained for $G = C_2^4 \oplus C_{2n}$ when $n \ge 93$ is odd.
\end{abstract}

\maketitle

\smallskip
\section{Introduction}\label{sec:intro}

Let $H$ be an atomic monoid (for instance, a Krull monoid or a domain). For a non-unit element $a \in H$, let $\mathsf{L}(a) \subseteq \mathbb{N}$ denote its set of factorization lengths, i.e., the set of all positive integers $\ell$ such that $a$ can be written as a product of $\ell$ atoms (irreducible elements) of $H$. A central topic in factorization theory is the study of the structure of sets of lengths and their unions. For each $k \in \mathbb{N}$, let
\[
\mathcal{U}_k(H) = \bigcup_{\substack{a \in H \\ k \in \mathsf{L}(a)}} \mathsf{L}(a)
\]
be the union of all sets of lengths containing $k$, and define 
$$\lambda_k(H) = \min \mathcal{U}_k(H) \quad \text{ and } \quad \rho_k(H) = \sup \mathcal{U}_k(H).$$ 
The later is called the \emph{$k$-th elasticity} of $H$. 

If $H$ is a Krull monoid with finite class group $G$ such that every class contains a prime divisor (for example, rings of integers of algebraic number fields), then there exists a transfer homomorphism from $H$ onto the monoid $\mathcal{B}(G)$ of zero-sum sequences over $G$ (see \cite{Ge-HK06a, Ge09a}). Consequently, $\mathcal{U}_k(H) = \mathcal{U}_k(\mathcal{B}(G))$, $\lambda_k(H) = \lambda_k(\mathcal{B}(G))$, and $\rho_k(H) = \rho_k(\mathcal{B}(G))$, which we simply denote by $\mathcal{U}_k(G)$, $\lambda_k(G)$, and $\rho_k(G)$, respectively. 

Recall that the \emph{Davenport constant} $\mathsf{D}(G)$ of a finite abelian group $G$ is the maximal length of a minimal zero-sum sequence. If $G \cong C_{n_1} \oplus \dots \oplus C_{n_r}$ with $1 < n_1 \mid \dots \mid n_r$, then $\mathsf{D}(G) \ge \mathsf{D}^*(G) := 1 + \sum_{i=1}^r (n_i - 1)$, with equality known to hold for $p$-groups and groups of rank $r \le 2$, though strict inequality can occur in general (see \cite{Ge-Sc92, Ma92, Ge-HK06a}). The exponent of $G$ is $\exp(G) = n_r$.

By a theorem of Freeze and Geroldinger (see \cite[Theorem~3.1.3]{Ge09a}), $\mathcal{U}_k(G) = [\lambda_k(G), \rho_k(G)]$ is a finite discrete interval for every $k \in \mathbb{N}$, and its minimum $\lambda_k(G)$ can be expressed explicitly in terms of $\mathsf{D}(G)$ and $\rho_{2j+1}(G)$ \cite[Corollary~3.1.4]{Ge09a} (see also \cite{Ge-Gr-Yu15}). Thus, determining the sets $\mathcal{U}_k(G)$ reduces completely to determining $\mathsf{D}(G)$ and $\rho_{2k+1}(G)$.

For $|G| \ge 3$ and every $k \in \mathbb{N}$, it is known (see \cite[Lemma~6.3.2]{Ge-HK06a} and \cite{Ge-Gr-Yu15}) that $\rho_{2k}(G) = k\,\mathsf{D}(G)$ and
\begin{equation} \label{eq:general-bounds}
	k\,\mathsf{D}(G) + 1 \le \rho_{2k+1}(G) \le k\,\mathsf{D}(G) + \left\lfloor \frac{\mathsf{D}(G)}{2} \right\rfloor.
\end{equation}
For cyclic groups, equality holds at the lower bound $\rho_{2k+1}(G) = k\,\mathsf{D}(G) + 1$ for every $k \in \mathbb{N}$. By contrast, for non-cyclic groups, Geroldinger, Grynkiewicz, and Yuan \cite{Ge-Gr-Yu15} conjectured that eventually in $k$, the upper bound in \eqref{eq:general-bounds} is attained.

\begin{conjecture}[{\cite[Conjecture 1]{Ge-Gr-Yu15}}]\label{conj:rho}
	Let $H$ be a Krull monoid with finite noncyclic class group $G$. 
	Then there exists $k^* \in \mathbb{N}$ such that 
	\begin{equation} \label{eq:upper-equality}
		\rho_{2k+1}(H) = k\,\mathsf{D}(G) + \left\lfloor \frac{\mathsf{D}(G)}{2} \right\rfloor \qquad \text{for every } k \ge k^*.
	\end{equation}
\end{conjecture}
Fan and Zhong \cite{Fa-Zh16} later proved the previous conjecture under the hypothesis $\mathsf{D}(G) = \mathsf{D}^*(G)$ without providing any bound for $k^*$. Determining the precise value or growth of the threshold $k^*$ (or establishing~\eqref{eq:upper-equality} for explicit families of groups) remains a delicate open problem in the area, closely tied to the inverse Davenport problem of determining the structural characterization of minimal zero-sum sequences of maximal length $\mathsf{D}(G)$. Recently, Shi, Fan and Li \cite[Theorem~1.2]{Sh-Fa-Li26} proved (also under ${\sf D}(G) = {\sf D}^*(G)$) that $k^* \le 5 \exp(G) - 2$, and if the rank $r$ of $G$ is even, then $k^* \le \max\{1,\exp(G)-2\}$.

Several important classes of groups were already investigated in \cite{Ge-Gr-Yu15}. Specifically, Geroldinger, Grynkiewicz, and Yuan \cite[Theorem~1 and Corollaries~2--3]{Ge-Gr-Yu15} completely resolved the case of elementary abelian $p$-groups $G = C_p^r$ with $r \ge 2$, showing that~\eqref{eq:upper-equality} holds with $k^* = 1$. In the same paper, groups of rank two were studied (see \cite[Theorem~2 and Corollaries~4--5]{Ge-Gr-Yu15}). In particular, \cite[Corollary~5]{Ge-Gr-Yu15} establishes that for $G = C_2 \oplus C_{2n}$ and $n \ge 3$, we have $k^* > 1$. However, the proof of \cite[Theorem~2]{Ge-Gr-Yu15} relies heavily on the structural characterization of minimal zero-sum sequences of maximal length $\mathsf{D}(G)$ over rank-two groups and proceeds through a lengthy case-by-case analysis.

In the present paper, we study $\rho_{2k+1}(G)$ for groups of the form $G = C_2^{r} \oplus C_{2n}$ with $n \ge 2$. On the Davenport constant of groups of the form $C_2^{r} \oplus C_{2n}$, see \cite{Ma92, Sc11b, Sa-Ch14a, Zh23a}. In particular, $\mathsf{D}(G) = \mathsf{D}^*(G) = 2n + r$ holds for $r \in \{1,2,3\}$ and for several infinite subfamilies, whereas for $r \ge 4$ and $n$ odd one can have $\mathsf{D}(G) > \mathsf{D}^*(G)$ \cite{Ma92, Sa-Ch14a, Zh23a} (see also Proposition \ref{prop:D(G)=D*(G)}). For instance, Mazur \cite{Ma92} showed that $\lim_{r \to \infty} [{\sf D}(G) - {\sf D}^*(G)] = \infty$. Furthermore, the inverse Davenport problem has been completely
solved for $r=2$ by Schmid \cite{Sc11b}. For $r\geq 3$,
only concentration results for long minimal zero-sum sequences
are available \cite{Sc11b, Sa-Ch14a}. Moreover, the
inverse problem for finite abelian groups of rank $2$ has also
been completely solved through a series of works; see, for instance, \cite[Main Proposition 7]{Ge-Gr-Yu15}.

Our main contributions are threefold. First, in Section~\ref{sec:lower}, using explicit constructions, the Merging Lemma from \cite{Ge-Gr-Yu15}, and an inductive $C_2^2$-lifting technique, we extend the rank-two bounds from \cite[Corollary~5]{Ge-Gr-Yu15} to all ranks, culminating in Theorem \ref{thm:main-n2}, which states that Conjecture \ref{conj:rho} holds for the group $G = C_2^{r} \oplus C_4$ for every $r, k \ge 1$.

Second, instead of a protracted combinatorial case-by-case analysis, we propose a streamlined reduction via character sums and discrete Fourier inversion (developed in Section~\ref{sec:fourier} and applied in Sections~\ref{sec:non-attainment} and ~\ref{sec:conjrho}). While Fourier-analytic methods are classical in additive combinatorics, character sums remain comparatively underexplored in zero-sum problems arising from factorization theory; particularly in the study of unions of sets of lengths and $k$-th elasticities, where arguments are predominantly combinatorial. Here, projecting onto the cyclic quotient $G/G[2] \cong \mathbb{Z}/n\mathbb{Z}$ (together with coupled characters on $C_2^{r} \oplus C_{2n}$) translates factorization obstructions directly into multiplicity equations, allowing us to show that the threshold $k^* = 1$ for $n = 2$ cannot extend to $n \ge 3$ and that $k^*$ grows with $n$. Specifically, (see Proposition \ref{prop:rho3-rank2} and Theorems \ref{prop:rho3-rank3} and \ref{thm:rho3-general-r-large}) 
\begin{itemize}
	\item For $r \in \{1,2\}$ and every $n \ge 3$, we prove that $\rho_3(G) < 3n + 3 = \mathsf{D}(G) + \lfloor \mathsf{D}(G)/2 \rfloor$, so $k^* \ge 2$.
	\item For $r \ge 3$ and $n \ge 2^{r+4} + 2(r+1)^2$, we likewise prove that $\rho_3(G) < 3n + 4 = \mathsf{D}(G) + \lfloor \mathsf{D}(G)/2 \rfloor$, notably without requiring a full inverse Davenport characterization.
\end{itemize}

We finally disprove Conjecture \ref{conj:rho} by considering the group $G=C_2^4\oplus C_{2n}$ of rank $5$, where $n\geq 93$ is odd. In particular, we have ${\sf D}(C_2^4\oplus C_{2n}) = {\sf D}^*(C_2^4\oplus C_{2n}) + 1$ and show that
$$\rho_{2k+1}(C_2^4\oplus C_{2n}) \le k\,{\sf D}(C_2^4\oplus C_{2n}) + \left\lfloor \frac{{\sf D}(C_2^4\oplus C_{2n})}{2} \right\rfloor - 1 \qquad \text{ for every $k \in \mathbb N$.}$$
This group was chosen because it belongs to a particularly interesting class of finite abelian groups for which the Davenport constant exceeds the trivial lower bound ${\sf D}^*(G)$. In fact, it is among the groups of relatively small rank for which the strict inequality ${\sf D}(G)>{\sf D}^*(G)$ is known to occur, making it a natural candidate for investigating the limitations of the conjectured bound.

The paper is organized as follows. In Section~\ref{sec:prelim}, we fix our notation and recall the basic definitions concerning zero-sum sequences and elasticities of a group, as well as the notion of spread and the Merging Lemma. Section~\ref{sec:longatoms} gathers the known results on the Davenport constant and the inverse problem for $C_2^{r} \oplus C_{2n}$, and establishes our explicit linear concentration bound for $C_2^3 \oplus C_{2n}$. In Section~\ref{sec:lower}, we derive the exact value for $\rho_{2k+1}(C_2^{r} \oplus C_{4})$ for every $k \ge 1$ via explicit constructions, the Merging Lemma, and an inductive $C_2^2$-lifting technique. Section~\ref{sec:fourier} introduces the character-sum and discrete Fourier inversion framework, establishing the pairing criterion used throughout the rest of the paper. In Section~\ref{sec:non-attainment}, we apply this framework to prove the non-attainment results for $\rho_3$. 
In Section \ref{sec:conjrho}, we disprove Conjecture \ref{conj:rho} using the group $C_2^4 \oplus C_{2n}$ for $n \ge 93$ odd. Finally, Section~\ref{sec:remarks} concludes with remarks and open questions regarding existence and the exact growth of the threshold $k^*$.

\smallskip
\section{Basic definitions} \label{sec:prelim}

Let $\mathbb{N}$ denote the set of positive integers, $\mathbb{N}_0 = \mathbb{N} \cup \{0\}$, and for $a, b \in \mathbb{Z}$, let $[a, b] = \{z \in \mathbb{Z} \mid a \le z \le b\}$. Throughout, let $G$ be an additively written finite abelian group, and let $G[2] = \{g \in G \mid 2g = 0\}$ denote its $2$-torsion subgroup.

Let $\mathcal{F}(G)$ be the free abelian monoid with basis $G$. An element $S \in \mathcal{F}(G)$ is called a \emph{sequence} over $G$ and is written multiplicatively as
\[
S = g_1 \cdots g_\ell = \prod_{g \in G} g^{\mathsf{v}_g(S)},
\]
where $\mathsf{v}_g(S) \in \mathbb{N}_0$ is the \emph{multiplicity} of $g$ in $S$. We denote by $\operatorname{supp}(S) = \{g \in G \mid \mathsf{v}_g(S) > 0\}$ the \emph{support} of $S$, by $|S| = \ell = \sum_{g \in G} \mathsf{v}_g(S)$ its \emph{length}, by $\sigma(S) = \sum_{i=1}^\ell g_i \in G$ its \emph{sum}, and set $-S = (-g_1) \cdots (-g_\ell)$. The {\em trivial sequence} is the only sequence of length $0$. A sequence $T \in \mathcal{F}(G)$ is a \emph{subsequence} of $S$ (written $T \mid S$) if $\mathsf{v}_g(T) \le \mathsf{v}_g(S)$ for all $g \in G$, in which case $ST^{-1}$ denotes the sequence obtained by removing the terms of $T$ from $S$.
Moreover, for any subset $K \subseteq G$, we write $S_K = \prod_{g \in K} g^{\mathsf{v}_g(S)}$ for the subsequence of $S$ consisting of the terms lying in $K$. Any group homomorphism $\varphi \colon G \to G'$ extends naturally to a monoid homomorphism $\varphi \colon \mathcal{F}(G) \to \mathcal{F}(G')$ via $\varphi(S) = \varphi(g_1) \cdots \varphi(g_\ell)$.
Throughout, for any function $f \colon G \to \mathbb{C}$ and any sequence $S = g_1 \cdots g_\ell \in \mathcal{F}(G)$, we write
\[
\sum_{g \in S} f(g) := \sum_{i=1}^\ell f(g_i) = \sum_{g \in \operatorname{supp}(S)} \mathsf{v}_g(S)\,f(g)
\]
for the sum over the terms of $S$ counted with multiplicity.

The submonoid of \emph{zero-sum sequences} over $G$ is
\[
\mathcal{B}(G) = \{S \in \mathcal{F}(G) \mid \sigma(S) = 0\}.
\]
Its set of atoms (or irreducible elements), called \emph{minimal zero-sum sequences}, is denoted by $\mathcal{A}(G)$. The \emph{Davenport constant} of $G$ is 
$$\mathsf{D}(G) = \max\{|U| \mid U \in \mathcal{A}(G)\}.$$ 
Let $C_n$ denote a cyclic group of order $n \ge 2$. If $G \cong C_{n_1} \oplus \dots \oplus C_{n_r}$ with $1 < n_1 \mid \dots \mid n_r$, then we set $\mathsf{D}^*(G) := 1 + \sum_{i=1}^r (n_i - 1) \le \mathsf{D}(G)$. 

We also recall the notion of the index of a zero-sum sequence over a cyclic group (see \cite{Ge-HK06a, Sa-Ch14a}). Let $S \in \mathcal{B}(C_n)$ be a zero-sum sequence. For each generator $g \in C_n$ (i.e., $\operatorname{ord}(g) = n$), every element $x \in C_n$ can be written uniquely as $x = k_x g$ with $k_x \in [0, n-1]$. The \emph{$g$-norm} of $S$ is defined by
\[
\|S\|_g = \frac{1}{n}\sum_{x \in S} k_x \in \mathbb{N}_0,
\]
and the \emph{index} of $S$ is
\[
\operatorname{ind}(S) = \min\big\{ \|S\|_g \;\big|\; g \in C_n \text{ with } \operatorname{ord}(g) = n \big\}.
\]
If $S \in \mathcal{A}(C_n)$ has length $|S| \ge 2$, then $0 \notin S$, so $k_x \in [1, n-1]$ for every term $x \mid S$ and $\operatorname{ind}(S) \ge 1$. We say that $S$ has \emph{index $1$} (relative to $g$) if $\|S\|_g = 1$, that is, $\sum_{x \in S} k_x = n$; in that case, since every term $x \ne g$ satisfies $k_x \ge 2$, we immediately obtain $n \ge \mathsf{v}_g(S) + 2\big(|S| - \mathsf{v}_g(S)\big)$, whence $\mathsf{v}_g(S) \ge 2|S| - n$. By a theorem of Chen and Savchev (see \cite[Lemma~2.4]{Sa-Ch14a}), every minimal zero-sum sequence $S \in \mathcal{A}(C_n)$ of length $|S| \ge \lfloor n/2 \rfloor + 2$ has index $1$.

\subsection{Union of sets of lenghts and elasticities}

Every $S \in \mathcal{B}(G)$ factors into atoms, and we let 
\[
\mathsf{L}(S) = \mathsf{L}_G(S) = \{\ell \in \mathbb{N}_0 \mid S = U_1 \cdots U_\ell \text{ with } U_i \in \mathcal{A}(G)\}
\]
be its \emph{set of lengths}. For $k \in \mathbb{N}$, we set
\[
\mathcal{U}_k(G) = \bigcup_{\substack{S \in \mathcal{B}(G) \\ k \in \mathsf{L}(S)}} \mathsf{L}(S), \qquad \rho_k(G) = \sup \mathcal{U}_k(G) \qquad \text{and} \qquad \lambda_k(G) = \min \mathcal{U}_k(G).
\]

If $H$ is a Krull monoid with finite class group $G$ such that every class contains a prime divisor, then there exists a transfer homomorphism from $H$ onto the monoid $\mathcal{B}(G)$ of zero-sum sequences over $G$. Consequently, $\mathcal{U}_k(H) = \mathcal{U}_k(\mathcal{B}(G)) = \mathcal{U}_k(G)$, $\lambda_k(H) = \lambda_k(\mathcal{B}(G)) = \lambda_k(G)$, and $\rho_k(H) = \rho_k(\mathcal{B}(G)) = \rho_k(G)$. 

It is a fundamental result of Freeze and Geroldinger (see \cite[Theorem~3.1.3]{Ge09a}) that $\mathcal{U}_k(G)$ is a finite discrete interval for every $k \in \mathbb{N}$, namely $\mathcal{U}_k(G) = [\lambda_k(G), \rho_k(G)]$. Moreover, as shown in \cite[Corollary~3.1.4]{Ge09a} (see also \cite{Ge-Gr-Yu15}), the minima $\lambda_k(G)$ can be expressed explicitly in terms of $\mathsf{D}(G)$ and the invariants $\rho_{2j+1}(G)$. Explicitly, writing $k = j\,\mathsf{D}(G) + r$ with $j \in \mathbb{N}_0$ and $r \in [1, \mathsf{D}(G)]$, we have
\[
\lambda_{j\mathsf{D}(G) + r}(G) = \begin{cases}
	2j + 1, & \text{if } 1 \le r \le \rho_{2j+1}(G) - j\,\mathsf{D}(G), \\
	2j + 2, & \text{if } \rho_{2j+1}(G) - j\,\mathsf{D}(G) < r \le \mathsf{D}(G).
\end{cases}
\]
Consequently, determining the sets $\mathcal{U}_k(G)$ reduces completely to determining $\rho_{2k+1}(G)$ and ${\sf D}(G)$.

We say that a lower bound $\rho_k(G) \ge \omega$ holds \emph{with spread} $X \in \mathcal{F}(\{2,3\})$ (of length $|X| = \omega$) if there exist atoms $U_1, \dots, U_k \in \mathcal{A}(G)$ and $V_1, \dots, V_\omega \in \mathcal{A}(G)$ such that $U_1 \cdots U_k = V_1 \cdots V_\omega$ and $X = |V_1| \cdots |V_\omega| \in \mathcal{F}(\{2,3\})$. This notion was introduced in \cite{Ge-Gr-Yu15}. Moreover, for every finite abelian group $G$ with $|G| \ge 3$ and all $a, b, k \in \mathbb{N}$ (see \cite[Lemma~6.3.2]{Ge-HK06a}, \cite{Ga-Ge09}, and \cite{Ge-Gr-Yu15}):
\[
\rho_{a+b}(G) \ge \rho_a(G) + \rho_b(G), \qquad
\rho_{2k}(G) = k\,\mathsf{D}(G), \qquad
k\,\mathsf{D}(G) + 1 \le \rho_{2k+1}(G) \le k\,\mathsf{D}(G) + \left\lfloor \frac{\mathsf{D}(G)}{2} \right\rfloor.
\]




In order to lift factorizations into atoms of lengths $2$ and $3$ across direct sums, we make use of the notion of spread together with the following {\em Merging Lemma}. 

\begin{lemma}\label{3.4}
	Let $G = G_1 \oplus G_2$ be a finite abelian group where $G_1, G_2 \subset G$ are nontrivial subgroups such that $\rho_3(G_1) \ge \omega_1$ and $\rho_3(G_2) \ge \omega_2$ both hold with respective spreads $X, Y \in \mathcal{F}(\{2,3\})$.
	\begin{enumerate}
		\item[(a)] If $\mathsf{v}_3(X) + \mathsf{v}_3(Y) \ge 1$, then $\rho_3(G) \ge \omega_1 + \omega_2 - 1$ holds with spread $Z \in \mathcal{F}(\{2,3\})$ having $\mathsf{v}_3(Z) = \mathsf{v}_3(X) + \mathsf{v}_3(Y) - 1$.
		\item[(b)] If $\operatorname{supp}(X) = \operatorname{supp}(Y) = \{2\}$, then $\rho_3(G) \ge \omega_1 + \omega_2 - 2$ holds with spread $Z \in \mathcal{F}(\{2,3\})$ having $\mathsf{v}_3(Z) = 1$.
	\end{enumerate}
\end{lemma}

\begin{proof}
	See \cite[Lemma~3]{Ge-Gr-Yu15}.
\end{proof}


\smallskip
\section{Long minimal zero-sum sequences over $C_2^{r} \oplus C_{2n}$}\label{sec:longatoms}

In this section we collect the known results on the Davenport constant and its inverse problem for groups of the form $C_2^{r} \oplus C_{2n}$. We start with the values of Davenport constant.

\begin{proposition} \label{prop:D(G)=D*(G)}
	Let $G = C_2^r \oplus C_{2n}$ with $r, n \in \mathbb{N}$, and let $\mathsf{D}^*(G) = 2n + r$. Then the following hold:
	\begin{enumerate}
		\item[(a)] If $r \le 3$, then $\mathsf{D}(G) = \mathsf{D}^*(G)$ for all $n \ge 1$.
		\item[(b)] If $n$ is a power of $2$, then $\mathsf{D}(G) = \mathsf{D}^*(G)$ for all $r \ge 1$.
		\item[(c)] If $r \le 2^{\mathsf{v}_2(n)+1} - 1$, then $\mathsf{D}(G) = \mathsf{D}^*(G)$.
		\item[(d)] If $r = 4$ and $n$ is even, then $\mathsf{D}(G) = \mathsf{D}^*(G)$.
		\item[(e)] If $r = 4$ and $n \ge 70$ is odd, then $\mathsf{D}(G) = \mathsf{D}^*(G) + 1$.
		\item[(f)] If $r = 5$ and $n \ge 149$ is even, then $\mathsf{D}(G) = \mathsf{D}^*(G)$.
		\item[(g)] If $r = 5$ and $n \ge 149$ is odd, then $\mathsf{D}(G) = \mathsf{D}^*(G) + 1$.
		\item[(h)] If $r \ge 4$ and $n \ge \left\lceil \frac{3r+2}{r+2}(2^{r+1}-1) \right\rceil - r + 1$, then $\mathsf{D}(G) \le 2n + r^2$.
	\end{enumerate}
\end{proposition}

\begin{proof}
	Item~(a) is classical: the case $r = 1$ is due to Olson (see \cite[Theorem~5.8.3]{Ge-HK06a}), the case $r = 2$ is proved in \cite{Sc11b}, and the case $r = 3$ is established by Baayen for odd $n$ (see \cite{Ge-HK06a}). Item~(b) follows directly from Olson's theorem for $p$-groups with $p = 2$ (see \cite[Theorem~5.5.9]{Ge-HK06a}). Item~(c) can be found in \cite[Corollary~4.2.13]{Ge09a}. Items~(d) and~(e) are proved in \cite[Theorem~5.8]{Sa-Ch14a} (see also \cite{Ge-Sc92} for odd $n \ge 3$). Items~(f) and~(g) are proved in \cite[Theorem~2]{Zh23a}. Finally, item~(h) follows from the general upper bound in \cite[Section~6]{Sa-Ch14a} under the given constraint on $n$.
\end{proof}

In the following, we state the known inverse Davenport problem for the group $C_2 \oplus C_{2n}$. We start with rank $2$.

\begin{lemma}\label{lem:c2c2ninverse}
	Let $n \in \mathbb N$ and $G = C_2\oplus C_{2n}$.
	Then $S \in \mathcal F(G)$ is a minimal zero-sum sequence of maximum length ${\sf D}(G) = 2n+1$ if and only if it has one of the following forms:
	\begin{enumerate}
		\item $$S=e_2^{2n-1}(x_1e_2+e_1)(x_2e_2+e_1) \qquad \text{{\bf(Type I(a))}},$$ 
		where $\{e_1,e_2\}$ is a basis of $G$, 		$\operatorname{ord}(e_1)=2$, $\operatorname{ord}(e_2)=2n$, and $x_1,x_2\in[0,2n-1]$ with $x_1+x_2\equiv 1\pmod{2n}$;
		or
		$$S=e_1\prod_{i=1}^{2n}(x_i e_1+e_2) \qquad \text{{\bf(Type I(b))}},$$ 
		where $\{e_1,e_2\}$ is a basis of $G$, $\operatorname{ord}(e_1)=2$, $\operatorname{ord}(e_2)=2n$, and $x_1,\ldots,x_{2n}\in\{0,1\}$ with $x_1+\cdots+x_{2n}\equiv 1\pmod 2$.
		
		\item (Only when $n\geq 3$)
		$$S=f_1f_2^{2n-1}(f_2-f_1), \qquad \text{{\bf(Type II)}}$$
		where $\{f_1,f_2\}$ is a generating set for $G$ satisfying $\operatorname{ord}(f_2)=2n$, $\operatorname{ord}(f_1)>2$, and $2f_1\neq 2f_2$.
	\end{enumerate}
\end{lemma}

\begin{proof}
	It follows from \cite[Main Proposition 7]{Ge-Gr-Yu15} with $m=2$.
\end{proof}

For $G = C_2^2 \oplus C_{2n}$, the inverse problem related to Davenport constant, that is, the complete classification of all minimal zero-sum sequences of maximal length $\mathsf{D}(G) = 2n + 2$, was solved by Schmid~\cite{Sc11b}.

\begin{lemma}[{\cite[Theorem~3.13]{Sc11b}}] \label{lem:schmid-inverse}
	Let $n \in \mathbb{N}$ and $G = C_2^2 \oplus C_{2n}$. Then $S \in \mathcal{F}(G)$ is a minimal zero-sum sequence of maximum length $\mathsf{D}(G) = 2n + 2$ if and only if there exists a basis $\{f_1, f_2, f_3\}$ of $G$ with $\operatorname{ord}(f_1) = \operatorname{ord}(f_2) = 2$ and $\operatorname{ord}(f_3) = 2n$ such that $S$ is equal to one of the following sequences:
	\begin{enumerate}
		\item $f_3^{v_3}(f_3+f_2)^{v_2}(f_3+f_1)^{v_1}(-f_3+f_2+f_1)$ with $v_1, v_2, v_3 \in \mathbb{N}$ odd, $v_3 \ge v_2 \ge v_1$, and $v_3 + v_2 + v_1 = 2n + 1$.
		\item $f_3^{v_3}(f_3+f_2)^{v_2}(af_3+f_1)(-af_3+f_2+f_1)$ with $v_2, v_3 \in \mathbb{N}$ odd, $v_3 \ge v_2$, $v_2 + v_3 = 2n$, and $a \in [2, n-1]$.
		\item $f_3^{2n-1}(af_3+f_2)(bf_3+f_1)(cf_3+f_2+f_1)$ with $a + b + c = 2n + 1$, where $a \le b \le c$, $a, b \in [2, n-1]$, and $c \in [2, 2n-3] \setminus \{n, n+1\}$.
		\item $f_3^{2n-1-2v}(f_3+f_2)^{2v}f_2(af_3+f_1)((1-a)f_3+f_2+f_1)$ with $v \in [0, n-1]$ and $a \in [2, n-1]$.
		\item $f_3^{2n-2}(af_3+f_2)((1-a)f_3+f_2)(bf_3+f_1)((1-b)f_3+f_1)$ with $a, b \in [2, n-1]$ and $a \ge b$.
		\item $\prod_{i=1}^{2n}(f_3+d_i) f_2 f_1$, where $T = \prod_{i=1}^{2n} d_i \in \mathcal{F}(\langle f_1, f_2 \rangle)$ satisfies $\sigma(T) = f_1 + f_2$.
	\end{enumerate}
\end{lemma}

In contrast to $C_2^2 \oplus C_{2n}$, no complete classification of minimal zero-sum sequences of maximal length is known for $C_2^{r} \oplus C_{2n}$ with $r \ge 3$ (see \cite{Sc11b, Sa-Ch14a}), except for $r=4$ and $n \ge 70$ odd. The following result will be used as a counterexample for Conjecture \ref{conj:rho} in Section \ref{sec:conjrho}.

\begin{lemma}[{\cite[Theorem~5.9]{Sa-Ch14a}}]\label{lem:inverse-r5-nodd}
	Let $n \ge 70$ be odd and $G = C_2^4 \oplus C_{2n}$. Then $S \in \mathcal F(G)$ is a minimal zero-sum sequence of maximum length ${\sf D}(G) = 2n+5$ if and only if there exist a basis $\{e_1,e_2,e_3,e_4,a\}$ of $G$ with $\operatorname{ord}(e_i)=2$ for $1 \le i \le 4$ and $\operatorname{ord}(a) = 2n$ such that $S = a^{2k-3}UB$, where 
	\begin{align*}
		U &= \prod_{i=1}^3 \left( e_i + \frac{n+1}{2}a \right) \left( e_1 + e_2 + e_3 + \frac{n-1}{2}a \right), \qquad \text{ and } \\
		B &= \prod_{i=1}^3 \left( e_i + e_4 + \frac{n+1}{2}a \right) \left( e_1 + e_2 + e_3 + e_4 + \frac{n+1}{2}a \right).
	\end{align*}
\end{lemma}

The following lemma gathers the projected bounds needed for our character-sum arguments in Section~\ref{sec:non-attainment}: the first part follows directly from Lemma~\ref{lem:schmid-inverse}, whereas the second establishes an explicit linear concentration bound for $C_2^3 \oplus C_{2n}$ via the $2G$-augmentation method of Chen and Savchev \cite{Sa-Ch14a}.

Before stating the lemma, for $G = C_2^{r} \oplus C_{2n}$, we let $\pi \colon G \to G/G[2] \cong \mathbb Z/n\mathbb Z$ denote the canonical epimorphism $(x_1,\dots,x_r,z) \mapsto z \pmod n$.

\begin{lemma} \label{lem:inverse-conc}
	Let $G = C_2^r \oplus C_{2n}$ with $r \ge 2$ and $n \ge 3$.
	\begin{enumerate}
		\item[(a)] Suppose $r = 2$. Let $U \in \mathcal{A}(G)$ with $|U| = \mathsf{D}(G) = 2n + 2$, and set $k_0 = |U_{G[2]}|$ and $\bar{g} = \pi(f_3) \in \mathbb{Z}/n\mathbb{Z}$, where $\{f_1, f_2, f_3\}$ is the basis from Lemma~\ref{lem:schmid-inverse}. Then $\operatorname{ord}(\bar{g}) = n$, $k_0 \in \{0, 1, 2\}$, $k_0 + \max\mathsf{L}_{\mathbb{Z}/n\mathbb{Z}}(\pi(U_{G \setminus G[2]})) \le 4$, and $\mathsf{v}_{\bar{g}}(\pi(U)) \ge 2n - 2$ (with $\mathsf{v}_{\bar{g}}(\pi(U)) \ge 2n - 1$ whenever $k_0 \ge 1$).
		\item[(b)] Suppose $r \ge 3$ and $n \ge 2^{r+2} - r - 1$, and set $c_r = 2^{r+3} - 2r - 6$ (note that $n \ge 28$ and $c_3 = 52$ when $r = 3$). For every $U \in \mathcal{A}(G)$ with $|U| \ge 2n + r - 1$ (in particular, with $|U| \ge \mathsf{D}(G) - 1$), there exists an element $a \in \operatorname{supp}(U)$ of order $2n$ such that $\bar{g} := \pi(a) \in \mathbb{Z}/n\mathbb{Z}$ has order $n$ and satisfies $\mathsf{v}_{\bar{g}}(\pi(U)) \ge 2n - c_r$.
	\end{enumerate}
\end{lemma}

\begin{proof}
	(a) Since $G[2] = \langle f_1, f_2, nf_3 \rangle \cong \mathbb{Z}_2^3$ has $\mathsf{D}(G[2]) = 4$, $U$ cannot contain $5$ disjoint subsequences whose sums lie in $G[2]$ (otherwise some nonempty proper subset of them would sum to $0$ in $G$), which gives $k_0 + \max\mathsf{L}_{\mathbb{Z}/n\mathbb{Z}}(\pi(U_{G \setminus G[2]})) \le 4$. Moreover, $\operatorname{ord}(f_3) = 2n$ implies $\operatorname{ord}(\pi(f_3)) = n$ and $\pi(f_3+f_1) = \pi(f_3+f_2) = \pi(f_3) = \bar{g}$. Inspecting families~(1)--(6) of Lemma~\ref{lem:schmid-inverse} directly yields $k_0 = 2$ in~(6), $k_0 = 1$ in~(4), and $k_0 = 0$ in~(1)--(3) and~(5), as well as $\mathsf{v}_{\bar{g}}(\pi(U)) \ge 2n - 2$ (and $\ge 2n - 1$ in~(4) and~(6)).
	
	(b) Consider the subgroup $2G = \{2g \mid g \in G\} \cong \mathbb{Z}/n\mathbb{Z}$. Multiplication by $2$ induces an isomorphism $G/G[2] \xrightarrow{\sim} 2G$, so for any $x, y \in G$ we have $2x = 2y$ if and only if $\pi(x) = \pi(y)$ in $\mathbb{Z}/n\mathbb{Z}$.
	
	Given $U \in \mathcal{A}(G)$ with $|U| \ge 2n + r - 1$ (note that $\mathsf{D}(G) \ge \mathsf{D}^*(G) = 2n + r$, so $|U| \ge \mathsf{D}(G) - 1$ implies $|U| \ge 2n + r - 1$), set $y = |U_{2G}|$ and partition $U_{G \setminus 2G} = U U_{2G}^{-1}$ as follows. Within each proper $2G$-coset $U' \subset G \setminus 2G$, pair up its terms in $U$ arbitrarily into disjoint pairs $P_1, \dots, P_\ell$ until at most one term remains in each proper $2G$-coset. Since $G/2G \cong C_2^{r+1}$ has $2^{r+1} - 1$ nonzero elements, at most $2^{r+1} - 1$ leftover terms remain, and their sum lies in $2G$. Decomposing the sequence of leftover terms into minimal nonempty subsequences $B_1, \dots, B_m$ with sums in $2G$, each block $B_i$ has length $|B_i| \ge 3$ (as no two terms lie in the same $2G$-coset). Writing $t = \sum_{i=1}^m |B_i|$, we have $3m \le t \le 2^{r+1} - 1$, and hence $t - 2m \le 2^{r+1} - 3$ and $t - m \le 2^{r+1} - 2$ (indeed, if $m = 0$ then $t = 0$, while if $m \ge 1$ then $t \le 2^{r+1} - 1$ gives both bounds).
	
	Set
	\[
	\beta = U_{2G} \cdot \prod_{j=1}^{\ell} \sigma(P_j) \cdot \prod_{i=1}^{m} \sigma(B_i) \in \mathcal{F}(2G).
	\]
	Then $\sigma(\beta) = \sigma(U) = 0$, and any nonempty zero-sum subsequence of $\beta$ induces a nonempty zero-sum subsequence of $U$ in $G$; since $U \in \mathcal{A}(G)$, it follows that $\beta \in \mathcal{A}(2G)$. Moreover, $|U| = y + 2\ell + t$ and $|\beta| = y + \ell + m$, whence
	\[
	2|\beta| = |U| + y - (t - 2m) \ge (2n + r - 1) + y - (2^{r+1} - 3) = 2n + y - A_r,
	\]
	where $A_r := 2^{r+1} - r - 2 \ge 11$. In particular, $|\beta| \ge n - \lfloor A_r/2 \rfloor$ and $n - |\beta| \le \lfloor A_r/2 \rfloor$; since $n \ge 2^{r+2} - r - 1 > A_r + 4$, we have $|\beta| \ge \lfloor n/2 \rfloor + 2$. Since $\beta$ has index~$1$ relative to a generator $g \in 2G$ of order $n$, writing every term $x$ of $\beta$ as $k_x g$ ($k_x \in [1, n-1]$) gives $\sum_{x \in \beta} k_x = n$, $\mathsf{v}_g(\beta) \ge 2|\beta| - n \ge n + y - A_r$, and at most $|\beta| - (2|\beta| - n) = n - |\beta| \le \lfloor A_r/2 \rfloor$ terms of $\beta$ distinct from $g$.
	
	Let $\ell_g$ be the number of pairs $P_j$ with $\sigma(P_j) = g$. Since at most $y$ copies of $g$ in $\beta$ belong to $U_{2G}$ and at most $m$ arise from $B_1, \dots, B_m$, we obtain
	\[
	\ell_g \ge (2|\beta| - n) - y - m = |U| - n - (t - m) \ge (2n + r - 1) - n - (2^{r+1} - 2) = n - (2^{r+1} - r - 1) \ge 2^{r+1} > 2^{r+1} - 1
	\]
	(as $n \ge 2^{r+2} - r - 1$). Suppose a proper $2G$-coset $U'$ contains at least two pairs $P_1 = u_1 u_2$ and $P_2 = u_3 u_4$ with $\sigma(P_1) = \sigma(P_2) = g$. Re-pairing them as $P_1' = u_1 u_3$ and $P_2' = u_2 u_4$ (note that $\sigma(P_1'), \sigma(P_2') \in 2G \setminus \{0\}$ since $u_1,u_2,u_3,u_4 \in U'$ and $U \in \mathcal{A}(G)$) yields a new minimal zero-sum sequence $\beta' = \beta g^{-2}\sigma(P_1')\sigma(P_2') \in \mathcal{A}(2G)$ of length $|\beta'| = |\beta| \ge \lfloor n/2 \rfloor + 2$. Again, $\beta'$ has index~$1$ relative to a generator $g' \in 2G$ such that at most $n - |\beta'| \le \lfloor A_r/2 \rfloor$ terms of $\beta'$ differ from $g'$. Since
	\[
	\mathsf{v}_g(\beta') \ge \mathsf{v}_g(\beta) - 2 \ge n - A_r - 2 \ge (2^{r+2} - r - 1) - (2^{r+1} - r - 2) - 2 = 2^{r+1} - 1 > \lfloor A_r/2 \rfloor,
	\]
	we must have $g' = g$. Writing $\sigma(P_1') = k_1 g$ and $\sigma(P_2') = k_2 g$ with $k_1, k_2 \in [1, n-1]$, the index-$1$ property of $\beta'$ relative to $g$ forces $k_1 + k_2 = 1 + 1 = 2$, hence $k_1 = k_2 = 1$, i.e., $u_1 + u_3 = u_2 + u_4 = g$. Combining this with $u_1 + u_2 = u_3 + u_4 = g$ gives $u_2 = u_3$ and $u_1 = u_4$. Applying the same argument to the re-pairing $\{u_1 u_4, u_2 u_3\}$ yields $u_1 + u_4 = u_2 + u_3 = g$, and therefore $2u_1 = 2u_2 = 2u_3 = 2u_4 = g$.
	
	Finally, since $\ell_g > 2^{r+1} - 1$ and there are only $2^{r+1} - 1$ proper $2G$-cosets, at least one proper $2G$-coset $U'$ contains at least two pairs summing to $g$, and at most $2^{r+1} - 2$ proper $2G$-cosets can contain a single pair summing to $g$. Pick any term $a \in U' \cap \operatorname{supp}(U)$ belonging to one of those pairs in $U'$, so that $2a = g$. We have $\operatorname{ord}(a) = 2n$: indeed, if $da = 0$ for some proper divisor $d \mid 2n$, then $d$ cannot be even (as $(d/2)g = da = 0$ contradicts $\operatorname{ord}(g) = n$), while if $d$ is odd then $dg = 2(da) = 0$ forces $n \mid d$, whence $n$ is odd and $d = n$; writing $1 = ud + 2v$ ($u, v \in \mathbb{Z}$) yields $a = u(da) + 2(va) = 2(va) \in 2G$, contradicting $a \in U' \subset G \setminus 2G$. Setting $\bar{g} = \pi(a) \in \mathbb{Z}/n\mathbb{Z}$, it follows that $\operatorname{ord}(\bar{g}) = n$ and every $u$ satisfying $2u = g = 2a$ projects to $\pi(u) = \bar{g}$. Since at least
	\[
	\ell_g - (2^{r+1} - 2) \ge n - (2^{r+1} - r - 1) - (2^{r+1} - 2) = n - (2^{r+2} - r - 3)
	\]
	pairs summing to $g$ consist of such elements, we conclude that
	\[
	\mathsf{v}_{\bar{g}}(\pi(U)) \ge 2\big(n - (2^{r+2} - r - 3)\big) = 2n - (2^{r+3} - 2r - 6) = 2n - c_r. \qedhere
	\]
\end{proof}

\smallskip
\section{On the $(2k+1)$-th elasticity of $C_2^r \oplus C_{4}$} \label{sec:lower}

We begin by recalling the case of elementary abelian $2$-groups, including the exact spread of the length-$2$ and length-$3$ factorizations needed for the Merging Lemma.

\begin{proposition} \label{prop:C2r}
	Let $G = C_2^r$ with $r \ge 2$. Then
	\[
	\rho_3(G) = \mathsf{D}(G) + \Big\lfloor \frac{\mathsf{D}(G)}{2} \Big\rfloor = (r+1) + \Big\lfloor \frac{r+1}{2} \Big\rfloor
	\]
	holds with a spread $X \in \mathcal{F}(\{2,3\})$ satisfying $\mathsf{v}_3(X) = 1$ if $r$ is even, and $\mathsf{v}_3(X) = 0$ if $r$ is odd.
\end{proposition}

\begin{proof}
	Note that $\mathsf{D}(C_2^r) = r + 1$. We proceed by induction on $r \ge 2$.
	For $r = 2$, write $C_2^2 = \langle e_1, e_2 \rangle$ and take $U_1 = U_2 = U_3 = e_1 e_2 (e_1+e_2) \in \mathcal{A}(C_2^2)$; then $U_1 U_2 U_3 = e_1^2 e_2^2 (e_1+e_2)^2 \cdot \big(e_1 e_2 (e_1+e_2)\big)$ has $4 = 3 + \lfloor 3/2 \rfloor$ atoms with spread $2^3 \cdot 3$ ($\mathsf{v}_3 = 1$).
	For $r = 3$, write $C_2^3 = \langle e_1, e_2, e_3 \rangle$ and take $U_1 = e_1 e_2 e_3 (e_1+e_2+e_3)$, $U_2 = e_1 e_2 (e_1+e_3)(e_2+e_3)$, and $U_3 = e_3 (e_1+e_2+e_3)(e_1+e_3)(e_2+e_3)$ in $\mathcal{A}(C_2^3)$; then $U_1 U_2 U_3$ factors into $6 = 4 + \lfloor 4/2 \rfloor$ atoms of length $2$, giving spread $2^6$ ($\mathsf{v}_3 = 0$).
	
	For $r \ge 4$, decompose $C_2^r = C_2^{r-2} \oplus C_2^2$. By the induction hypothesis, $\rho_3(C_2^{r-2}) \ge (r-1) + \lfloor (r-1)/2 \rfloor$ holds with spread $X_0$ satisfying $\mathsf{v}_3(X_0) = 1$ if $r$ is even and $\mathsf{v}_3(X_0) = 0$ if $r$ is odd, while $\rho_3(C_2^2) \ge 4$ holds with spread $Y_0 = 2^3 \cdot 3$ ($\mathsf{v}_3(Y_0) = 1$). Since $\mathsf{v}_3(X_0) + \mathsf{v}_3(Y_0) \ge 1$, Lemma~\ref{3.4} yields
	\[
	\rho_3(C_2^r) \ge (r - 1) + \Big\lfloor \frac{r-1}{2} \Big\rfloor + 4 - 1 = (r + 1) + \Big\lfloor \frac{r+1}{2} \Big\rfloor
	\]
	with spread $Z$ satisfying $\mathsf{v}_3(Z) = \mathsf{v}_3(X_0) + 1 - 1 = \mathsf{v}_3(X_0)$. Matching the general upper bound~\eqref{eq:general-bounds} completes the proof.
\end{proof}

Next, we establish the base cases $r = 1$ and $r = 2$ for $C_2^r \oplus C_4$.

\begin{lemma} \label{lem:rank1-n2}
	Let $G = C_2 \oplus C_4$. Then $\rho_3(G) = \mathsf{D}(G) + \Big\lfloor \frac{\mathsf{D}(G)}{2} \Big\rfloor = 7$ with spread $2^7$.
\end{lemma}

\begin{proof}
	See \cite[Corollary~4]{Ge-Gr-Yu15}.
\end{proof}

\begin{lemma} \label{lem:rank2-n2}
	Let $G = C_2^2 \oplus C_4$. Then $\rho_3(G) = \mathsf{D}(G) + \Big\lfloor \frac{\mathsf{D}(G)}{2} \Big\rfloor = 9$ with spread $2^9$.
\end{lemma}

\begin{proof}
	Let $G = \langle e_1, e_2, e_3 \rangle$, where $\operatorname{ord}(e_1) = \operatorname{ord}(e_2) = 2$ and $\operatorname{ord}(e_3) = 4$. By Proposition~\ref{prop:D(G)=D*(G)}, $\mathsf{D}(G) = 6$. Consider the following three zero-sum sequences:
	\begin{align*}
		U_1 &= e_2(e_1+e_2)(e_1+e_3)^2(e_2+e_3)(e_1+e_2+e_3), \\
		U_2 &= e_3^3(e_1-e_3)(e_2-e_3)(e_1+e_2-e_3), \\
		U_3 &= e_2(-e_3)^3(e_1+e_2)(e_1-e_3).
	\end{align*}
	Then $U_i \in \mathcal{A}(G)$ and $|U_i| = \mathsf{D}(G) = 6$ for each $i \in [1,3]$, and $U_1 U_2 U_3$ factors into $9$ atoms of length $2$, giving spread $2^9$.
\end{proof}

We now combine these results to prove that the upper bound in~\eqref{eq:general-bounds} is attained for the general rank $r \ge 1$ at $n = 2$ for all $k \ge 1$.

\begin{theorem} \label{thm:main-n2}
	Let $H$ be a Krull monoid with class group $G = C_2^r \oplus C_4$ with $r \in \mathbb{N}$ such that every class contains a prime divisor. Then
	\[
	\rho_{2k+1}(H) = k\,\mathsf{D}(G) + \left\lfloor \frac{\mathsf{D}(G)}{2} \right\rfloor \qquad \text{for every } k \ge 1.
	\]
\end{theorem}

\begin{proof}
	Since $\rho_{2k+1}(H) = \rho_{2k+1}(G)$, it suffices to consider $\rho_{2k+1}(G)$. The upper bound $\rho_{2k+1}(G) \le k\,\mathsf{D}(G) + \lfloor \mathsf{D}(G)/2 \rfloor$ holds for all $k \ge 1$ by~\eqref{eq:general-bounds}. Moreover, using
	\[
	\rho_{2k+1}(G) \ge \rho_{2(k-1)}(G) + \rho_3(G) = (k - 1)\mathsf{D}(G) + \rho_3(G) \qquad \text{for all } k \ge 1,
	\]
	it suffices to prove the lower bound for $k = 1$, namely $\rho_3(G) \ge \mathsf{D}(G) + \lfloor \mathsf{D}(G)/2 \rfloor$.
	
	Note that $\mathsf{D}(G) = \mathsf{D}^*(G) = r + 4$ by Proposition~\ref{prop:D(G)=D*(G)}(a). The cases $r = 1$ and $r = 2$ follow immediately from Lemma~\ref{lem:rank1-n2} and Lemma~\ref{lem:rank2-n2}, respectively. 
	Assume now that $r \ge 3$.
	
	\smallskip
	\begin{itemize}
		\item If $r$ is even, set $G_1 = C_2^2 \oplus C_4$ and decompose $G = G_1 \oplus G_2$ with $G_2 = C_2^{r-2}$. Since $r - 2 \ge 2$ is even, Proposition~\ref{prop:C2r} gives $\rho_3(G_2) = (r - 1) + \frac{r - 2}{2}$ with a spread $Y$ satisfying $\mathsf{v}_3(Y) = 1$. By Lemma~\ref{lem:rank2-n2}, $\rho_3(G_1) = 9$ holds with spread $X = 2^9$ ($\mathsf{v}_3(X) = 0$). Since $\mathsf{v}_3(X) + \mathsf{v}_3(Y) = 1$, Lemma~\ref{3.4} yields
		\[
		\rho_3(G) \ge 9 + (r - 1) + \frac{r - 2}{2} - 1 = (r + 4) + \frac{r + 4}{2} = \mathsf{D}(G) + \left\lfloor \frac{\mathsf{D}(G)}{2} \right\rfloor.
		\]
		\item If $r$ is odd, set $G_1' = C_2 \oplus C_4$ and decompose $G = G_1' \oplus G_2$ with $G_2 = C_2^{r-1}$. Since $r - 1 \ge 2$ is even, Proposition~\ref{prop:C2r} gives $\rho_3(G_2) = (r - 2) + \frac{r - 3}{2}$ with a spread $Y$ satisfying $\mathsf{v}_3(Y) = 1$. Since $\rho_3(G_1') = 10$ holds with spread $X = 2^{10}$ ($\mathsf{v}_3(X) = 0$), Lemma~\ref{3.4} yields
		\[
		\rho_3(G) \ge 10 + (r - 2) + \frac{r - 3}{2} - 1 = (r + 4) + \frac{r + 3}{2} = \mathsf{D}(G) + \left\lfloor \frac{\mathsf{D}(G)}{2} \right\rfloor.
		\]
	\end{itemize}
	This completes the proof.
\end{proof}

\section{Characters and discrete Fourier inversion} \label{sec:fourier}

Let $H$ be a finite abelian group and let $\widehat{H} = \operatorname{Hom}(H, \mathbb{C}^\times)$ denote its character group. For any sequence $A \in \mathcal{F}(H)$ and $\chi \in \widehat{H}$, the character sum $\sum_{h \in A} \chi(h)$ satisfies the standard orthogonality relation
\[
\mathsf{v}_{h_0}(A) = \frac{1}{|H|} \sum_{\chi \in \widehat{H}} \overline{\chi(h_0)} \sum_{h \in A} \chi(h) \qquad \text{for every } h_0 \in H.
\]
This yields the following inversion identities, which convert character-sum obstructions into multiplicity equations.

\begin{lemma} \label{lem:fourier}
	Let $H$ be a finite abelian group with character group $\widehat{H}$, and let $A \in \mathcal{F}(H)$. Then for every $h_0 \in H$,
	\[
	\mathsf{v}_{h_0}(A) - \mathsf{v}_{-h_0}(A) = \frac{2}{|H|} \sum_{\chi \in \widehat{H}} \operatorname{Im}\big(\chi(h_0)\big)\,\operatorname{Im}\!\left(\sum_{h \in A} \chi(h)\right).
	\]
	In particular:
	\begin{enumerate}
		\item[(a)] For $H = \mathbb{Z}/n\mathbb{Z}$, $\zeta_n = e^{2\pi i/n}$, $\psi_c(x) = \zeta_n^{cx}$ ($c \in [0, n-1]$), and any $x_0 \in \mathbb Z/n\mathbb Z$ with $2x_0 \ne 0$,
		\[
		\frac{1}{n}\sum_{c=1}^{n-1} \sin\!\left(\frac{2\pi c x_0}{n}\right) \operatorname{Im}\!\left(\sum_{x \in A} \psi_c(x)\right)
		= \frac{1}{2}\Big(\mathsf{v}_{x_0}(A) - \mathsf{v}_{-x_0}(A)\Big).
		\]
		\item[(b)] For $H = \mathbb{Z}_2^3 \oplus \mathbb{Z}_3$, $\omega = e^{2\pi i/3}$, $\chi_\ell(v; t) = (-1)^{\ell(v)}\omega^t$ ($\ell \in (\mathbb{Z}_2^3)^*$), and $\Delta_\ell(A) := \frac{2}{\sqrt{3}}\operatorname{Im}\big(\sum_{g \in A} \chi_\ell(g)\big)$,
		\[
		\frac{1}{8}\sum_{\ell \in (\mathbb{Z}_2^3)^*} (-1)^{\ell(v_0)}\Delta_\ell(A) = \mathsf{v}_{(v_0;1)}(A) - \mathsf{v}_{(v_0;2)}(A) \qquad \text{for every } v_0 \in \mathbb{Z}_2^3.
		\]
	\end{enumerate}
\end{lemma}

\begin{proof}
	By the orthogonality of characters on $H$,
	\[
	\mathsf{v}_{h_0}(A) = \frac{1}{|H|}\sum_{\chi \in \widehat{H}} \overline{\chi(h_0)} \sum_{h \in A} \chi(h).
	\]
	Subtracting the corresponding expression for $-h_0$ and using $\overline{\chi(h_0)} - \chi(h_0) = -2i\operatorname{Im}(\chi(h_0))$, we obtain
	\[
	\mathsf{v}_{h_0}(A) - \mathsf{v}_{-h_0}(A) = \frac{1}{|H|} \sum_{\chi \in \widehat{H}} \big(-2i\operatorname{Im}(\chi(h_0))\big) \sum_{h \in A} \chi(h).
	\]
	Taking real parts on both sides yields the main formula. Part~(a) follows immediately by specializing to $H = C_n \cong \mathbb Z/n\mathbb Z$ (noting $\operatorname{Im}(\psi_c(x_0)) = \sin(2\pi c x_0 / n)$ and that the $c = 0$ term vanishes). Part~(b) follows directly from the orthogonality of the characters $(-1)^{\ell(v)}$ on $\mathbb{Z}_2^3$, since $\frac{1}{8}\sum_{\ell \in (\mathbb{Z}_2^3)^*} (-1)^{\ell(v - v_0)} = \mathbf{1}_{v = v_0}$ and $\frac{2}{\sqrt{3}}\operatorname{Im}(\omega^t)$ equals $0, 1, -1$ for $t = 0, 1, 2$, respectively.
\end{proof}

The next immediate consequence explains how factorizations into atoms of length $2$ (with at most one small exceptional atom) are detected by character sums.

\begin{corollary} \label{cor:pairing-criterion}
	Let $G$ be a finite abelian group, let $\pi \colon G \to H$ be a group homomorphism, and suppose $S \in \mathcal{F}(G)$ has the form
	\[
	S = V_0^* \cdot \prod_{j=1}^M g_j(-g_j)
	\]
	for some $V_0^* \in \mathcal{F}(G)$ and $g_1, \dots, g_M \in G$. Then:
	\begin{enumerate}
		\item[(a)] For every $\chi \in \widehat{G}$, $\operatorname{Im}\big(\sum_{g \in S} \chi(g)\big) = \operatorname{Im}\big(\sum_{g \in V_0^*} \chi(g)\big)$.
		\item[(b)] For every $h_0 \in H$ with $2h_0 \ne 0$,
		\[
		\Big|\mathsf{v}_{h_0}(\pi(S)) - \mathsf{v}_{-h_0}(\pi(S))\Big|
		= \Big|\mathsf{v}_{h_0}(\pi(V_0^*)) - \mathsf{v}_{-h_0}(\pi(V_0^*))\Big|
		\le |V_0^*|.
		\]
		In particular, if $V_0^*$ is trivial, then $\operatorname{Im}\big(\sum_{g \in S}\chi(g)\big) = 0$ for every $\chi \in \widehat{G}$ and $\mathsf{v}_{h_0}(\pi(S)) = \mathsf{v}_{-h_0}(\pi(S))$ for every $h_0 \in H$.
	\end{enumerate}
\end{corollary}

\begin{proof}
	For each $j \in [1,M]$ and $\chi \in \widehat{G}$, we have $\chi(g_j) + \chi(-g_j) = \chi(g_j) + \overline{\chi(g_j)} = 2\operatorname{Re}(\chi(g_j)) \in \mathbb{R}$, which gives~(a). Part~(b) follows by applying~(a) to all characters of the form $\psi \circ \pi$ ($\psi \in \widehat{H}$) and invoking Lemma~\ref{lem:fourier} for $\pi(S)$ and $\pi(V_0^*)$.
\end{proof}

\section{Non-attainment for $\rho_3$}
\label{sec:non-attainment}

In this section, we use character sums, Lemma~\ref{lem:fourier} and Corollary~\ref{cor:pairing-criterion} to show that the threshold $k^*=1$ in Theorem~\ref{thm:main-n2} does not extend to $n\geq 3$. We divide the argument into the cases $r=1$, $r=2$ and $r\geq 3$. The case $r=1$ was previously established in \cite[Theorem~2]{Ge-Gr-Yu15} using a substantially longer argument. We include a new proof, which illustrates our character-sum approach and provides a considerably shorter derivation of this known result.

\begin{proposition}[{\cite[Theorem~2]{Ge-Gr-Yu15}}] \label{prop:rho3-rank2}
	Let $H$ be a Krull monoid with class group $G = C_2 \oplus C_{2n}$ with $n \ge 3$ such that every class contains a prime divisor. Then
	\[
	\rho_3(H) < \mathsf{D}(G) + \Big\lfloor \frac{\mathsf{D}(G)}{2} \Big\rfloor = 3n + 1.
	\]
\end{proposition}

\begin{proof}
	It suffices to consider $\rho_3(G)$.
	
	Let $G = \langle e_1, e_2 \rangle$ with $\operatorname{ord}(e_1) = 2$ and $\operatorname{ord}(e_2) = 2n$. We have $\mathsf{D}(G) = \mathsf{D}^*(G) = 2n + 1$, so $\rho_3(G) \le 3n + 1$ by~\eqref{eq:general-bounds}. Suppose to the contrary that $\rho_3(G) = 3n + 1$, and let
	\[
	S := u_1 u_2 u_3 = v_1 \cdots v_{3n+1}
	\]
	for some $u_1, u_2, u_3, v_1, \dots, v_{3n+1} \in \mathcal{A}(G)$ with $|u_1| \ge |u_2| \ge |u_3|$. No $v_j$ equals $0$ (otherwise removing $0$ from both sides yields $4n + 2 \ge |u_2 u_3| \ge 2(3n) = 6n$, impossible since $n \ge 3$). Hence $|v_j| \ge 2$ for every $j$, whence $|S| \ge 6n + 2$. As $|u_i| \le 2n + 1$ for each $i \in [1,3]$, we have $|u_1| = |u_2| = 2n + 1$, $2n \le |u_3| \le 2n + 1$, and $|S| \in \{6n + 2, 6n + 3\}$. Therefore, two cases can occur:
	\begin{itemize}
		\item \textbf{Form~1:} $|u_1| = |u_2| = |u_3| = 2n + 1$, and $S = V_3 \cdot \prod_{j=1}^{3n} g_j(-g_j)$, where $V_3 \in \mathcal{A}(G)$ has $|V_3| = 3$ and $g_j \in G \setminus \{0\}$.
		\item \textbf{Form~2:} $|u_1| = |u_2| = 2n + 1$, $|u_3| = 2n$, and $S = \prod_{j=1}^{3n+1} g_j(-g_j)$ with $g_j \in G \setminus \{0\}$. Letting $p_{ii'}$ be the number of inverse pairs between $u_i$ and $u_{i'}$, we have $p_{12} + p_{13} = 2n + 1$, $p_{12} + p_{23} = 2n + 1$, and $p_{13} + p_{23} = 2n$, whence $p_{12} = n + 1$ and $p_{13} = p_{23} = n$.
	\end{itemize}
	
	Let $\pi \colon G \to G/G[2] \cong \mathbb{Z}/n\mathbb{Z}$ be the canonical projection with $\pi(e_1) = 0$ and $\pi(e_2) = 1 \in \mathbb{Z}/n\mathbb{Z}$, where $G[2] = \langle e_1, ne_2 \rangle \cong \mathbb{Z}_2^2$ has $\mathsf{D}(G[2]) = 3$. By Corollary~\ref{cor:pairing-criterion}(b), for every $x_0 \in \mathbb{Z}/n\mathbb{Z}$ with $2x_0 \ne 0$:
	\begin{equation} \label{eq:rank2-fourier}
		\Big|\mathsf{v}_{x_0}(\pi(S)) - \mathsf{v}_{-x_0}(\pi(S))\Big| \le 3 \quad \text{in Form~1,} \qquad \text{and} \qquad \mathsf{v}_{x_0}(\pi(S)) - \mathsf{v}_{-x_0}(\pi(S)) = 0 \quad \text{in Form~2.}
	\end{equation}
	
	By Lemma~\ref{lem:c2c2ninverse}, every $U\in\mathcal{A}(G)$ of length $2n+1$ is of Type~I(a), Type~I(b), or Type~II. Under the hypotheses of the present argument, Type~I(a) does not occur. Thus, we only need to consider the following two cases:
	\begin{itemize}
		\item \textbf{Type~I(b):} $U = f_1 \prod_{i=1}^{2n}(x_i f_1 + f_2)$, where $\{f_1, f_2\}$ is a basis of $G$ with $\operatorname{ord}(f_1) = 2$ and $\operatorname{ord}(f_2) = 2n$; here $\pi(U) = 0 \cdot \bar{g}^{2n}$ with $\bar{g} = \pi(f_2)$ of order $n$.
		\item \textbf{Type~II:} $U = f_1 f_2^{2n-1}(-f_1 + f_2)$, where $\operatorname{ord}(f_2) = 2n$, $f_1 = f_1' + \alpha f_2$ with $\{f_1', f_2\}$ a basis of $G$, $\operatorname{ord}(f_1') = 2$, and $\alpha \in [1, 2n-1]$ with $\alpha \not\equiv 0, 1 \pmod n$; here $\pi(U) = \bar{g}^{2n-1}(\alpha\bar{g})((1-\alpha)\bar{g})$ with $\bar{g} = \pi(f_2)$ of order $n$.
	\end{itemize}
	In particular, $\mathsf{v}_{\bar{g}}(\pi(U)) \ge 2n - 1$ (with $\mathsf{v}_{\bar{g}}(\pi(U)) \le 2n$, since $n \nmid (2n+1)$ for $n \ge 3$). Also, in Form~2, $k_0 := |(u_3)_{G[2]}| \le 2$ (in fact $k_0 \le 1$, as $k_0 = 2$ leaves $2n - 2 \ge n$ terms in $\mathbb{Z}/n\mathbb{Z}$) and $k_0 + \max\mathsf{L}_{\mathbb{Z}/n\mathbb{Z}}(\pi(u_3 (u_3)_{G[2]}^{-1})) \le 3$ because $\mathsf{D}(G[2]) = 3$.
	
	We distinguish three cases: $n \ge 5$, $n = 4$, and $n = 3$.
	
	\medskip
	\noindent\textbf{Case 1:} $n \ge 5$.
	For each $U \in \mathcal{A}(G)$ of length $2n + 1$ with generator $\bar{g} \in \mathbb{Z}/n\mathbb{Z}$ as above, we have $\mathsf{v}_{-\bar{g}}(\pi(U)) \le 1$ (indeed, in Type~II, $\alpha + (1-\alpha) \equiv 1 \pmod n$ and $2(-1) \not\equiv 1 \pmod n$ for $n \ge 5$, so at most one of $\alpha\bar{g}, (1-\alpha)\bar{g}$ equals $-\bar{g}$).
	
	In \textbf{Form~1}, let $D = \{\bar{g}_1, \bar{g}_2, \bar{g}_3\} \subset \mathbb{Z}/n\mathbb{Z}$ be the set of distinct elements among $\bar{g}_1, \bar{g}_2, \bar{g}_3$ (so $2x_0 \ne 0$ for all $x_0 \in D$):
	\begin{itemize}
		\item If $\bar{g}_i \ne -\bar{g}_j$ for all $i,j \in [1,3]$, then $D \cap (-D) = \emptyset$, and summing over $x_0 \in D$ gives 
		$$\sum_{x_0 \in D}(\mathsf{v}_{x_0}(\pi(S)) - \mathsf{v}_{-x_0}(\pi(S))) \ge 3(2n-1) - 3(2) = 6n - 9 > 9,$$ 
		contradicting~\eqref{eq:rank2-fourier}.
		\item If $\bar{g}_2 = -\bar{g}_1$ and $\bar{g}_3 = \bar{g}_1$ (up to swapping $u_1, u_2$), taking $x_0 = \bar{g}_1$ gives 
		$$\mathsf{v}_{\bar{g}_1}(\pi(S)) - \mathsf{v}_{-\bar{g}_1}(\pi(S)) \ge 2(2n-1) - (2n + 1 + 1) = 2n - 4 > 3,$$ 
		contradicting~\eqref{eq:rank2-fourier}.
		\item If $\bar{g}_2 = -\bar{g}_1$ and $\bar{g}_3 \notin \{\bar{g}_1, -\bar{g}_1\}$, taking $x_0 = \bar{g}_3$ gives 
		$$\mathsf{v}_{\bar{g}_3}(\pi(S)) - \mathsf{v}_{-\bar{g}_3}(\pi(S)) \ge (2n-1) - (2 + 2 + 1) = 2n - 6 > 3,$$ 
		contradicting~\eqref{eq:rank2-fourier}.
	\end{itemize}
	
	In \textbf{Form~2}:
	\begin{itemize}
		\item If $\bar{g}_2 \ne -\bar{g}_1$, summing over $x_0 \in \{\bar{g}_1, \bar{g}_2\}$ gives 
		$$\sum_{x_0 \in \{\bar{g}_1,\bar{g}_2\}}(\mathsf{v}_{x_0}(\pi(u_1u_2)) - \mathsf{v}_{-x_0}(\pi(u_1u_2))) \ge 2(2n-1) - 2(2) = 4n - 6 > 2n = |u_3|,$$ 
		impossible since $u_3$ can cancel at most $2n$ terms in~\eqref{eq:rank2-fourier}.
		\item If $\bar{g}_2 = -\bar{g}_1$, since $p_{13} = p_{23} = n$ and each of $u_1, u_2$ has at most $2$ terms outside $\pi^{-1}(\bar{g}_1)$ and $\pi^{-1}(-\bar{g}_1)$, respectively, we obtain $\mathsf{v}_{-\bar{g}_1}(\pi(u_3)) \ge n - 2$ and $\mathsf{v}_{\bar{g}_1}(\pi(u_3)) \ge n - 2$. Thus $\pi(u_3)$ contains $n - 2$ disjoint pairs $\bar{g}_1(-\bar{g}_1)$, leaving $4$ elements of $u_3$ whose sum in $G$ lies in $G[2]$. As $k_0 \le 1$, at least $3$ of these $4$ elements lie outside $G[2]$ and form at least one more zero-sum in $\mathbb{Z}/n\mathbb{Z}$, giving 
		$$k_0 + \max\mathsf{L}_{\mathbb{Z}/n\mathbb{Z}}(\pi(u_3(u_3)_{G[2]}^{-1})) \ge (n - 2) + 1 = n - 1 \ge 4 > 3,$$ 
		a contradiction.
	\end{itemize}
	
	\medskip
	\noindent\textbf{Case 2:} $n = 4$ ($G = C_2 \oplus C_8$).
	Consider the character $\psi_1(g) = i^{\pi(g)}$ on $\mathbb{Z}/4\mathbb{Z}$. For any atom $U \in \mathcal{A}(G)$ of length $9$, Type~I(b) gives $\pi(U) \in \{0\cdot 1^8,\, 0\cdot 3^8\}$ ($\operatorname{Im}\sum_{g \in U} i^{\pi(g)} = \pm 8$) and Type~II (with $\alpha \in \{2,3,6,7\}$) gives $\pi(U) \in \{1^7\cdot 2\cdot 3,\, 3^7\cdot 2\cdot 1\}$ ($\operatorname{Im}\sum_{g \in U} i^{\pi(g)} = \pm 6$).
	
	In \textbf{Form~1}, for the length-$3$ atom $V_3$, its $\mathbb{Z}/4\mathbb{Z}$-projection $\pi(V_3)$ has sum $0$ in $\mathbb{Z}/4\mathbb{Z}$, so $\pi(V_3) \in \{0^3,\, 0\cdot 2^2,\, 0\cdot 1\cdot 3,\, 1^2\cdot 2,\, 3^2\cdot 2\}$, giving $\operatorname{Im}\sum_{g \in V_3} i^{\pi(g)} \in \{0, +2, -2\}$. However, by Corollary~\ref{cor:pairing-criterion}(a), $\sum_{j=1}^3 \operatorname{Im}\sum_{g \in u_j} i^{\pi(g)} = \operatorname{Im}\sum_{g \in V_3} i^{\pi(g)}$, which is impossible: no sum of three numbers from $\{\pm 8, \pm 6\}$ equals $0$ or $\pm 2$ (indeed, $\pm 8 \pm 8 \pm 8 \ne 0$, $\pm 6 \pm 6 \pm 8 \in \{\pm 4, \pm 8, \pm 20\}$, $\pm 6 \pm 8 \pm 8 \in \{\pm 6, \pm 10, \pm 22\}$, and $\pm 6 \pm 6 \pm 6 \in \{\pm 6, \pm 18\}$).
	
	In \textbf{Form~2}, we have $\sum_{j=1}^3 \operatorname{Im}\sum_{g \in u_j} i^{\pi(g)} = 0$ and $\mathsf{v}_1(\pi(S)) = \mathsf{v}_3(\pi(S))$:
	\begin{itemize}
		\item If $\bar{g}_2 \ne -\bar{g}_1$, then $\bar{g}_1 = \bar{g}_2$ (say $= 1$), giving 
		$$\mathsf{v}_1(\pi(u_1u_2)) - \mathsf{v}_3(\pi(u_1u_2)) \ge (7+7) - (1+1) = 12 > 8 = |u_3|,$$ 
		impossible.
		\item If $\bar{g}_2 = -\bar{g}_1$ (say $\bar{g}_1 = 1$, $\bar{g}_2 = 3$), then $p_{13} = p_{23} = 4$ and $\mathsf{v}_{\bar{g}_i}(\pi(u_i)) \ge 7$ imply $\mathsf{v}_3(\pi(u_3)) \ge 2$ and $\mathsf{v}_1(\pi(u_3)) \ge 2$. Since $k_0(u_3) \le 1$ and $k_0(u_3) + \max\mathsf{L}_{\mathbb{Z}/4\mathbb{Z}}(\pi(u_3(u_3)_{G[2]}^{-1})) \le 3$, if $k_0(u_3) = 1$ the $3$ terms outside $1^2\cdot 3^2\cdot 0$ give a third disjoint zero-sum ($1 + 3 > 3$, impossible); hence $k_0(u_3) = 0$ and the $4$ terms outside $1^2\cdot 3^2$ must form a single atom of length $4$ in $\mathbb{Z}/4\mathbb{Z}$, forcing $\pi(u_3) \in \{1^6\cdot 3^2,\, 3^6\cdot 1^2\}$ and $\operatorname{Im}\sum_{g \in u_3} i^{\pi(g)} = \pm 4$. However, $\operatorname{Im}\sum_{g \in u_1} i^{\pi(g)} \in \{+8, +6\}$ and $\operatorname{Im}\sum_{g \in u_2} i^{\pi(g)} \in \{-8, -6\}$ sum to $\{0, \pm 2\}$, impossible.
	\end{itemize}
	
	\medskip
	\noindent\textbf{Case 3: $n = 3$ ($G = G[2] \oplus 2G \cong \mathbb{Z}_2^2 \oplus \mathbb{Z}_3$).}
	Here $G[2] = \langle e_1, 3e_2 \rangle \cong \mathbb{Z}_2^2$ and $2G = \langle 4e_2 \rangle \cong \mathbb{Z}_3$ (with $e_2 = 3e_2 + 4e_2$), so elements write as $(v; t) := v + t(4e_2)$ with $v \in \mathbb{Z}_2^2$ and $t \in \mathbb{Z}_3 = \{0, 1, 2\}$. For $\ell \in (\mathbb{Z}_2^2)^*$, define 
	$$\chi_\ell(v; t) = (-1)^{\ell(v)}\omega^t \qquad (\omega = e^{2\pi i/3}) \qquad \text{ and } \qquad \Delta_\ell(A) = \frac{2}{\sqrt{3}}\operatorname{Im}\big(\sum_{g \in A}\chi_\ell(g)\big).$$ 
	By Fourier inversion on $\mathbb{Z}_2^2$, 
	$$\frac{1}{4}\sum_{\ell \in (\mathbb{Z}_2^2)^*} (-1)^{\ell(v_0)}\Delta_\ell(A) = \mathsf{v}_{(v_0;1)}(A) - \mathsf{v}_{(v_0;2)}(A)$$ for all $v_0 \in \mathbb{Z}_2^2$.
	
	Up to exchanging $t = 1$ and $t = 2$, every atom $U$ of length $7$ is:
	\begin{itemize}
		\item \textbf{Type~I(b)} ($k_0 = 1$): $(h; 0)\prod_{i=1}^6 (w_i; t_0)$ with $h \in \mathbb{Z}_2^2 \setminus \{0\}$ and $w_i \in \mathbb{Z}_2^2 \setminus \langle h \rangle$ ($\Delta_0 = \pm 6$);
		\item \textbf{Type~II} ($k_0 = 0$): $(v; t_0)^5 (a; -t_0)(a+v; -t_0)$ with $\{v, a\}$ a basis of $\mathbb{Z}_2^2$ ($\Delta_0 = \pm 3$).
	\end{itemize}
	Similarly, any atom $u_3$ of length $6$ has $k_0 \in \{0, 1\}$:
	\begin{itemize}
		\item if $k_0 = 1$, then $(k_1, k_2) \in \{(4,1),(1,4)\}$ ($\Delta_0 = \pm 3$), and to avoid a zero-sum of size $\le 4$, the $4$ terms in $t = t_0$ all lie in $\mathbb{Z}_2^2 \setminus \langle h \rangle$ while the term in $t = -t_0$ lies in $\langle h \rangle$ (where $(h; 0)$ is the $t=0$ term);
		\item if $k_0 = 0$, then $(k_1, k_2) = (3, 3)$ ($\Delta_0 = 0$), and $u_3$ must contain $(0; -t_0)$ (for if $0 \notin \operatorname{supp}(u_3)$, the $3$ terms in each $t$ cannot be all distinct, so one has a repetition $v^2$ and the other cannot use $v$ or repeat another vector $w$—else $v^2w^2 = 0$—nor sum to $v$ with distinct elements).
	\end{itemize}
	
	In \textbf{Form~1}, $\Delta_0(V_3) \in \{0, +3, -3\}$ (with $\Delta_0(V_3) = 0$ if and only if $V_3$ contains a $t=0$ term). By parity of $t=0$ terms and $\Delta_0(u_1) + \Delta_0(u_2) + \Delta_0(u_3) = \Delta_0(V_3)$:
	\begin{itemize}
		\item If $u_1, u_2, u_3$ are all Type~I(b), $V_3$ must contain all three $t=0$ terms, impossible since $|V_3| = 3$ and $\Delta_0(V_3) = 0 \ne \pm 6, \pm 18$.
		\item If $u_1, u_2$ are Type~I(b) and $u_3$ is Type~II, then $u_1, u_2$ share $(h; 0)$ and $\Delta_0(u_1) + \Delta_0(u_2) = 0$, so $\Delta_0(u_3) = \Delta_0(V_3) = \pm 3$ (say $+3$, so $V_3 = (x;1)(y;1)(x+y;1)$). Taking $\ell \in (\mathbb{Z}_2^2)^*$ with $\ker\ell = \langle h \rangle$ gives $\Delta_\ell(u_1) + \Delta_\ell(u_2) = -6 + 6 = 0$, whereas $\Delta_\ell(u_3) \in \{-5, +7\}$ and $\Delta_\ell(V_3) \in \{-1, +3\}$, contradicting $\Delta_\ell(S) = \Delta_\ell(V_3)$.
		\item If $u_1$ is Type~I(b) with $(h;0)$ and $u_2, u_3$ are Type~II, then $V_3 = (h;0)(x;1)(x+h;2)$ ($\Delta_0(V_3) = 0$), forcing $\Delta_0(u_1) = +6$ and $\Delta_0(u_2) = \Delta_0(u_3) = -3$ (up to sign). With $\ker\ell = \langle h \rangle$, we get $\Delta_\ell(u_1) = -6$, $\Delta_\ell(u_2), \Delta_\ell(u_3) \in \{+5, -7\}$, and $\Delta_\ell(V_3) = 0$, so $\Delta_\ell(S) \in \{+4, -8, -20\}$, contradicting $\Delta_\ell(S) = \Delta_\ell(V_3) = 0$.
		\item If $u_1, u_2, u_3$ are all Type~II, then up to sign $(\Delta_0(u_1),\Delta_0(u_2),\Delta_0(u_3)) = (+3, +3, -3)$ and $V_3 = (x;1)(y;1)(x+y;1)$. Taking $\ker\ell = \langle v_3 \rangle$ (where $u_3$ has $(v_3; 2)^5$) gives $\Delta_\ell(u_3) = -7$, $\Delta_\ell(u_1), \Delta_\ell(u_2) \in \{-5, +7\}$, and $\Delta_\ell(V_3) \in \{-1, +3\}$, whereas $-7 + \Delta_\ell(u_1) + \Delta_\ell(u_2) \in \{-17, -5, +7\}$, contradiction.
	\end{itemize}
	
	In \textbf{Form~2}, we have $\Delta_0(u_1) + \Delta_0(u_2) + \Delta_0(u_3) = 0$ and $\Delta_\ell(S) = 0$ for all $\ell \in (\mathbb{Z}_2^2)^*$:
	\begin{itemize}
		\item If $(\Delta_0(u_1), \Delta_0(u_2), \Delta_0(u_3)) = (+6, -6, 0)$, then $u_1, u_2$ are Type~I(b) with the same $(h;0)$, and $u_3$ has $k_0 = 0$, $(3, 3)$, so $u_3 = (v; t_0)^3(0; -t_0)(w; -t_0)(v+w; -t_0)$. Taking $\ker\ell = \langle h \rangle$ gives $\Delta_\ell(u_1) + \Delta_\ell(u_2) = 0$, while $\Delta_\ell(u_3) = \pm 4 \ne 0$ (whether $v = h$ or $v \ne h$), contradiction.
		\item If $(\Delta_0(u_1), \Delta_0(u_2), \Delta_0(u_3)) = (+6, -3, -3)$ (up to sign), then $u_1$ is Type~I(b) with $(h;0)$, $u_2$ is Type~II ($t_0 = 2$), and $u_3$ has $k_0 = 1$ with the same $(h;0)$ and $4$ terms in $t=2$. Taking $\ker\ell = \langle h \rangle$ gives $\Delta_\ell(u_1) = -6$, $\Delta_\ell(u_3) = +5$, and $\Delta_\ell(u_2) \in \{+5, -7\}$, whence $\Delta_\ell(S) \in \{+4, -8\}$, contradiction.
		\item If $(\Delta_0(u_1), \Delta_0(u_2), \Delta_0(u_3)) = (+3, -3, 0)$, then $u_1, u_2$ are Type~II (so $0 \notin \operatorname{supp}(u_1 u_2)$ in $\mathbb{Z}_2^2$), while $u_3$ has $k_0 = 0$, $(3,3)$ and hence contains $(0; -t_0)$, which cannot be paired in $u_1 u_2$, contradiction.
	\end{itemize}
	This contradiction completes the proof.
\end{proof}

We now deal with the case $r=2$.

\begin{theorem} \label{prop:rho3-rank3}
	Let $H$ be a Krull monoid with class group $G = C_2^2 \oplus C_{2n}$ with $n \ge 3$ such that every class contains a prime divisor. Then
	$$\rho_3(H) < \mathsf{D}(G) + \Big\lfloor \frac{\mathsf{D}(G)}{2} \Big\rfloor = 3n + 3.$$
\end{theorem}

\begin{proof}
	Again, it suffices to consider $\rho_3(G)$.
	
	Let $G = \langle e_1, e_2, e_3 \rangle$ with $\operatorname{ord}(e_1) = \operatorname{ord}(e_2) = 2$ and $\operatorname{ord}(e_3) = 2n$. By Proposition~\ref{prop:D(G)=D*(G)}, $\mathsf{D}(G) = 2n + 2$, so $\rho_3(G) \le 3n + 3$. Suppose to the contrary that $\rho_3(G) = 3n + 3$, and let $S := u_1 u_2 u_3 = v_1 \cdots v_{3n+3}$ for some $u_i, v_j \in \mathcal{A}(G)$. No $v_j$ equals $0$ (otherwise $|u_1 u_2| \le 4n + 4 < 6n + 4 \le |v_1 \cdots v_{3n+2}|$), whence $|v_j| \ge 2$ and $|u_i| \le 2n + 2$. From $3(2n + 2) = 2(3n + 3)$ we obtain $|u_1| = |u_2| = |u_3| = 2n + 2$ and $v_j = g_j(-g_j)$ ($g_j \in G \setminus \{0\}$). Since no $u_i$ contains an inverse pair $g(-g)$, every $v_j$ pairs a term of $u_i$ with a term of $u_{i'}$ ($i \ne i'$). Letting $p_{ii'}$ be the number of pairs between $u_i$ and $u_{i'}$, we get $p_{12} + p_{13} = p_{12} + p_{23} = p_{13} + p_{23} = 2n + 2$, so $p_{12} = p_{13} = p_{23} = n + 1$.
	
	Let $\pi \colon G \to G/G[2] \cong \mathbb{Z}/n\mathbb{Z}$ be the canonical projection with $\pi(e_1) = \pi(e_2) = 0$ and $\pi(e_3) = 1 \in \mathbb{Z}/n\mathbb{Z}$. By Corollary~\ref{cor:pairing-criterion} (with $V_0^*$ trivial), $\operatorname{Im}\big(\sum_{g \in S} \chi(g)\big) = 0$ for every $\chi \in \widehat{G}$, and in particular
	\begin{equation} \label{eq:pairing-Cn}
		\mathsf{v}_{x_0}(\pi(S)) - \mathsf{v}_{-x_0}(\pi(S)) = 0 \qquad \text{for every } x_0 \in \mathbb{Z}/n\mathbb{Z} \text{ with } 2x_0 \ne 0.
	\end{equation}
	We analyze the four cases $n = 3$, $n = 4$, $n = 5$, and $n \ge 6$ via Lemma~\ref{lem:schmid-inverse} and Lemma~\ref{lem:inverse-conc}(a).
	
	\medskip
	\noindent\textbf{Case 1:} $n = 3$ ($G = \langle e_1, e_2, e_3 \rangle = G[2] \oplus 2G \cong \mathbb{Z}_2^3 \oplus \mathbb{Z}_3$).
	
	Here $G[2] = \langle e_1, e_2, 3e_3 \rangle \cong \mathbb{Z}_2^3$ and $2G = \langle 4e_3 \rangle \cong \mathbb{Z}_3$ (with $e_3 = 3e_3 + 4e_3$), so every element of $G$ writes uniquely as $(v; t) := v + t(4e_3)$ with $v \in \mathbb{Z}_2^3$ and $t \in \mathbb{Z}_3 = \{0, 1, 2\}$. By Lemma~\ref{lem:fourier}(2) and Corollary~\ref{cor:pairing-criterion}(a), $\Delta_\ell(S) = 0$ for all $\ell \in (\mathbb{Z}_2^3)^*$ and $\mathsf{v}_{(v_0;1)}(S) - \mathsf{v}_{(v_0;2)}(S) = 0$ for all $v_0 \in \mathbb{Z}_2^3$.
	
	By Theorem~\ref{lem:schmid-inverse} (specialized to $n = 3$, where family~(3) is empty), for each $U \in \mathcal{A}(G)$ of length $8$ with basis $\{f_1, f_2, f_3\}$, we have $f_1, f_2 \in G[2] \setminus \{0\}$ and $f_3 = (v_3; t_0)$ with $v_3 \in \mathbb{Z}_2^3 \setminus \{0\}$ and $t_0 \in \{1, 2\}$. Up to exchanging $t = 1$ and $t = 2$, $U$ belongs to one of four types:
	\begin{itemize}
		\item \textbf{Type A} (family~(6), $k_0 = 2$): $(h_1;0)(h_2;0)\prod_{i=1}^6 (w_i; t_0)$, where $H = \langle h_1, h_2 \rangle \subset \mathbb{Z}_2^3$ is a plane and $w_i \in H + v_3$ ($\Delta_0 = \pm 6$);
		\item \textbf{Type B} (family~(4) with $a = 2$, $k_0 = 1$): $(h;0)\, w_1 \cdots w_5\, (b; -t_0)(c; -t_0)$, where $h \in \mathbb{Z}_2^3 \setminus \{0\}$ (so $f_2 = (h;0)$), $v_3 \in \mathbb{Z}_2^3 \setminus \langle h \rangle$, $w_i \in \{v_3, v_3+h\} \times \{t_0\}$, and $b + c \equiv v_3 \pmod{\langle h \rangle}$ ($\Delta_0 = \pm 3$);
		\item \textbf{Type C} (families~(1) and~(2) with $a = 2$, $k_0 = 0$): $(a; t_0)^5 (b; t_0)(c; t_0)(y; -t_0)$ or $(a; t_0)^3 (b; t_0)^3 (c; t_0)(y; -t_0)$, where $\{a,b,c\}$ is a basis of $\mathbb{Z}_2^3$ and $y = a + b + c$ ($\Delta_0 = \pm 6$);
		\item \textbf{Type D} (family~(5) with $a = b = 2$, $k_0 = 0$): $(v; t_0)^4 \prod_{w \in H_0 + e_0} (w; -t_0)$, where $H_0 \subset \mathbb{Z}_2^3$ is a plane, $v \in H_0 \setminus \{0\}$, and $e_0 \in \mathbb{Z}_2^3 \setminus H_0$ ($\Delta_0 = 0$).
	\end{itemize}
	Since $\Delta_0(u_1) + \Delta_0(u_2) + \Delta_0(u_3) = 0$ and every order-$2$ element $(h; 0)$ must occur an even number of times in $S$, five possibilities remain for $(\Delta_0(u_1), \Delta_0(u_2), \Delta_0(u_3))$:
	\begin{enumerate}
		\item $(+6,-6,0)$ with $u_1, u_2$ of Type~A and $u_3$ of Type~D. Parity of $t = 0$ terms implies that $u_1$ and $u_2$ to share the plane $H$. Taking $\ell \in (\mathbb{Z}_2^3)^*$ with $\ker\ell = H$, we have $\Delta_\ell(u_1) + \Delta_\ell(u_2) = -6 + 6 = 0$, whereas $\Delta_\ell(u_3) = \pm 8$ if $H_0 = H$ and $\Delta_\ell(u_3) = \pm 4$ if $H_0 \ne H$, contradicting $\Delta_\ell(S) = 0$.
		
		\item $(0,0,0)$, i.e., $u_1, u_2, u_3$ are all of Type~D. Write $u_i = (v_i; t_i)^4 \prod_{w \in H_i + e_i}(w; -t_i)$; without loss of generality, $t_1 = t_2 = 1$. If $v_1 = v_2$, then at $v_0 = v_1$ we obtain $\mathsf{v}_{(v_1;1)}(S) - \mathsf{v}_{(v_1;2)}(S) \ge 4 + 4 - 4 = 4 > 0$; if $v_1 \ne v_2$, choosing $v_0 \in \{v_1, v_2\} \setminus \{v_3\}$ (say $v_0 = v_1$) gives $\mathsf{v}_{(v_1;1)}(S) - \mathsf{v}_{(v_1;2)}(S) \ge 4 - 1 - 1 = 2 > 0$, a contradiction.
		
		\item $(+6,-6,0)$ with $u_1, u_2$ of Type~C and $u_3$ of Type~D. Without loss of generality, $u_3 = (v; 1)^4 \prod_{w \in H_0 + e_0}(w; 2)$, $u_1$ has basis $\{a_1, b_1, c_1\}$ in $t = 1$ and $(y_1; 2)$, and $u_2$ has basis $\{a_2, b_2, c_2\}$ in $t = 2$ and $(y_2; 1)$. Evaluating $\mathsf{v}_{(w;1)}(S) - \mathsf{v}_{(w;2)}(S) = 0$ at the four points $w \in H_0 + e_0$ (where $u_3$ contributes $-1$ and $u_2$ contributes at most $1$) implies that $\{a_1, b_1, c_1\} \subset H_0 + e_0$, whence $y_1 = a_1 + b_1 + c_1$ is the fourth point of $H_0 + e_0$ and $\mathsf{v}_{(v;1)}(u_1) = \mathsf{v}_{(v;2)}(u_1) = 0$. Evaluating at $v_0 = v$ gives $0 = 4 + \mathbf{1}_{y_2 = v} - \mathsf{v}_{(v;2)}(u_2)$, forcing $\mathsf{v}_{(v;2)}(u_2) = 5$ ($a_2 = v$) and $y_2 = v$. Then $a_2 + b_2 + c_2 = a_2$, so $b_2 = c_2$, contradicting that $\{a_2, b_2, c_2\}$ is a basis.
		
		\item $(+3,+3,-6)$, so $u_1, u_2$ are of Type~B with $t_0 = 1$.
		If $u_3$ is of Type~A with plane $H'$, then parity of $t = 0$ terms implies that $h_1, h_2 \in H'$ (where $(h_i; 0)$ is the $t=0$ term of $u_i$). Taking $\ker\ell = H'$ gives $\Delta_\ell(u_3) = +6$, and for $i \in \{1, 2\}$ the relations $h_i \in \ker\ell$ and $b_i + c_i \equiv v_3^{(i)} \pmod{\langle h_i \rangle}$ yield $\Delta_\ell(u_i) \in \{-5, +3, +7\}$; no sum of two elements from $\{-5, +3, +7\}$ with $+6$ equals $0$, contradicting $\Delta_\ell(S) = 0$.
		If $u_3$ is of Type~C, then $u_1$ and $u_2$ share the same $h$. Projecting onto $G/\langle (h;0) \rangle \cong C_2 \oplus C_6$, denote the image of $x \in G$ by $\bar{x}$ and set $\bar{g}_i = \overline{(v_3^{(i)}; 1)}$ ($\operatorname{ord}(\bar{g}_i) = 6$). For each $i \in \{1,2\}$, since $\overline{(b_i;2)} + \overline{(c_i;2)} = \bar{g}_i$, the two terms $(b_i;2), (c_i;2)$ cannot both lie in $\{-\bar{g}_1, -\bar{g}_2\}$ (if they were $-\bar{g}_1$ and $-\bar{g}_2$, then $-\bar{g}_1 - \bar{g}_2 = \bar{g}_i$ would give $2\bar{g}_i = -\bar{g}_{3-i}$, impossible since $\operatorname{ord}(2\bar{g}_i) = 3 \ne 6 = \operatorname{ord}(-\bar{g}_{3-i})$). Thus $u_1 u_2$ contains at most $2$ elements in $\{-\bar{g}_1, -\bar{g}_2\}$, leaving at least $10 - 2 = 8$ elements in $\{\bar{g}_1, \bar{g}_2\}$ to be cancelled by the $7$ terms of $t = 2$ in $u_3$, impossible.
		
		\item $(+3,-3,0)$, so $u_1, u_2$ are of Type~B with the same $t=0$ term $(h;0)$ and $u_3$ is of Type~D. Projecting onto $G/\langle (h;0) \rangle \cong C_2 \oplus C_6$, set $\bar{g}_1 = \overline{(v_3^{(1)}; 1)}$ and $\bar{g}_2 = \overline{(v_3^{(2)}; 2)}$ (both of order $6$). If $\bar{g}_2 \ne -\bar{g}_1$, then $-\bar{g}_1$ occurs at most once in $u_1$ (as $\overline{(b_1;2)} \ne \overline{(c_1;2)}$) and $0$ times in $u_2$, so $u_3$ must contain $-\bar{g}_1$ at least $4$ times; symmetrically, $u_3$ must contain $-\bar{g}_2$ at least $4$ times. However, in $\overline{u_3}$ only $\overline{(v; t_0)}^4$ has multiplicity $\ge 3$ (the four terms of $H_0 + e_0$ have multiplicity $\le 2$ modulo $(h;0)$ and lie in $t = -t_0$), impossible. If $\bar{g}_2 = -\bar{g}_1$, then $\bar{g}_1^5$ cancels $(-\bar{g}_1)^5$ in $\overline{u_1 u_2}$, leaving only four elements $\overline{(b_1;2)}, \overline{(c_1;2)}, \overline{(b_2;1)}, \overline{(c_2;1)}$ (at most one of which has $t = -t_0$ and can equal $-\overline{(v; t_0)}$, since $\overline{(b_i; 3-i)} - \overline{(c_i; 3-i)} = 3\bar{g}_i \ne 0$). Together with $\overline{H_0+e_0}$ (which contributes at most $1$ copy of $-\overline{(v; t_0)}$, as $H_0 + e_0$ maps outside $\overline{H_0} \ni \overline{v}$ if $h \in H_0$ and maps to four distinct elements if $h \notin H_0$), we get at most $2 < 4$ copies of $-\overline{(v; t_0)}$ to cancel $\overline{(v; t_0)}^4$, impossible.
	\end{enumerate}
	
	\medskip
	\noindent\textbf{Case 2:} $n = 4$ ($G = C_2^2 \oplus C_8$).
	
	Consider the character $\psi_1(g) = i^{\pi(g)}$, where $i = \zeta_4$. Evaluating $\pi(U)$ across families~(1)--(6) of Theorem~\ref{lem:schmid-inverse} for $n = 4$ (where $a, b, c \in [2, 3]$), we obtain up to exchanging $1 \leftrightarrow 3$ in $\mathbb{Z}/4\mathbb{Z}$:
	\[
	\pi(U) \in \begin{cases}
		\{0^2 \cdot 1^8,\; 0 \cdot 1^7 \cdot 2 \cdot 3,\; 1^9 \cdot 3,\; 1^8 \cdot 2^2\} &\implies \operatorname{Im}\sum_{g \in U} i^{\pi(g)} \in \{+8, +6\}, \\
		\{1^7 \cdot 3^3,\; 1^6 \cdot 2^2 \cdot 3^2\} &\implies \operatorname{Im}\sum_{g \in U} i^{\pi(g)} = +4,
	\end{cases}
	\]
	corresponding respectively to family~(6), family~(4), families~(1) and~(2) ($a = 3$), family~(2) ($a = 2$), family~(3) ($a = b = c = 3$), and family~(5).
	
	Set $x_j = \operatorname{Im}\big(\sum_{g \in u_j} i^{\pi(g)}\big) \in \{\pm 8, \pm 6, \pm 4\}$ for $j \in [1,3]$, so $x_1 + x_2 + x_3 = 0$. Reducing modulo $4$, the number of $x_j \in \{\pm 6\}$ must be even; if two of them were in $\{\pm 6\}$, their sum would be $0$ or $\pm 12$, and so the third to be $0$ or $\mp 12$, impossible. Thus $x_j \in \{\pm 8, \pm 4\}$ for all $j$. Writing $y_j = x_j/4 \in \{\pm 1, \pm 2\}$, the equation $y_1 + y_2 + y_3 = 0$ implies (up to permuting $u_1, u_2, u_3$ and possibly applying $g \mapsto -g$, which exchanges $1 \leftrightarrow 3$ in $\mathbb{Z}/4\mathbb{Z}$) that $(y_1, y_2, y_3) = (2, -1, -1)$, i.e., $(x_1, x_2, x_3) = (+8, -4, -4)$. Consequently, $\pi(u_1) \in \{0^2 \cdot 1^8,\, 1^9 \cdot 3,\, 1^8 \cdot 2^2\}$ and $\pi(u_2), \pi(u_3) \in \{3^7 \cdot 1^3,\, 3^6 \cdot 2^2 \cdot 1^2\}$.
	\begin{itemize}
		\item If $\pi(u_1) = 1^9 \cdot 3$, counting $1$'s and $3$'s we obtain $\pi(u_2) = \pi(u_3) = 3^6 \cdot 2^2 \cdot 1^2$; then $u_2, u_3$ together have four $1$'s and four $2$'s while $u_1$ has no $2$'s and only one $3$, making $p_{23} = 5$ impossible (if $u_2$ and $u_3$ form two pairs of $2$'s, two $1$'s remain in $u_2u_3$ to pair with $u_1$; otherwise two $2$'s remain in $u_2u_3$ with nothing to pair in $u_1$).
		
		\item If $\pi(u_1) \in \{0^2 \cdot 1^8,\, 1^8 \cdot 2^2\}$, then $u_1$ has eight $1$'s and no $3$'s.
		\begin{itemize}
			\item If $\pi(u_2) = \pi(u_3) = 3^7 \cdot 1^3$, then forming $p_{23} = 5$ pairs between $u_2$ and $u_3$ (each pairing a $1$ with a $3$) leaves $(3 + 3) - 5 = 1$ copy of $1$ in $u_2u_3$ requiring a $3$ in $u_1$, impossible.
			\item If one of $u_2, u_3$ has projection $3^6 \cdot 2^2 \cdot 1^2$ and the other has $3^7 \cdot 1^3$ (say $\pi(u_2) = 3^6 \cdot 2^2 \cdot 1^2$ and $\pi(u_3) = 3^7 \cdot 1^3$), then by Theorem~\ref{lem:schmid-inverse}(3) the three terms of $\pi = 1$ in $u_3$ are pairwise distinct, whereas by Theorem~\ref{lem:schmid-inverse}(5) all six terms of $\pi = 3$ in $u_2$ are equal to a single element $g_2 \in G$. Since $u_1$ has no terms of $\pi = 3$, at most one of the three terms of $\pi = 1$ in $u_3$ can be paired, a contradiction.
			\item If $\pi(u_2) = \pi(u_3) = 3^6 \cdot 2^2 \cdot 1^2$, then $u_2$ and $u_3$ each have at most two $1$'s, so each sends at least $6 - 2 = 4$ terms of $\pi = 3$ to $u_1$. By Theorem~\ref{lem:schmid-inverse}(5), all six terms of $\pi = 3$ in $u_j$ ($j \in \{2,3\}$) equal a single element $g_j \in G$ of order $8$, so $u_1$ must contain $(-g_2)^4(-g_3)^4$. Since every element $x = \alpha e_1 + \beta e_2 + \gamma e_3 \in G$ of order $8$ has $\gamma$ odd and hence satisfies $4x = 4e_3$, we obtain $(-g_2)^4(-g_3)^4 = 4e_3 + 4e_3 = 8e_3 = 0$, contradicting $u_1 \in \mathcal{A}(G)$.
		\end{itemize}
	\end{itemize}
	
	\medskip
	\noindent\textbf{Case 3:} $n = 5$ ($G = C_2^2 \oplus C_{10}$).
	
	By Lemma~\ref{lem:inverse-conc}(a), each $\pi(u_i)$ ($i \in [1,3]$) has an element $\bar{g}_i \in \mathbb{Z}/5\mathbb{Z}$ of order $5$ with $\mathsf{v}_{\bar{g}_i}(\pi(u_i)) \ge 8$ (leaving at most $4$ terms of $\pi(u_i)$ distinct from $\bar{g}_i$). Moreover, $\mathsf{v}_{-\bar{g}_i}(\pi(u_i)) \le 2$ (as $8\bar{g}_i + 4(-\bar{g}_i) \ne 0$ and $8\bar{g}_i + 3(-\bar{g}_i) + x = 0 \implies x = 0$, and so $k_0 = 1$ where $\mathsf{v}_{\bar{g}_i} \ge 9$), and $\mathsf{v}_{\bar{g}_i}(\pi(u_i)) \le 11$ (as $5 \nmid 12$). Let $D = \{\bar{g}_1, \bar{g}_2, \bar{g}_3\} \subset \mathbb{Z}/5\mathbb{Z}$ be the set of distinct elements among $\bar{g}_1, \bar{g}_2, \bar{g}_3$, and note that $2x_0 \ne 0$ for every $x_0 \in D$. 
	\begin{itemize}
		\item If $\bar{g}_i \ne -\bar{g}_j$ for all $i, j \in [1,3]$, then $D \cap (-D) = \emptyset$. In particular, for each $i \in [1,3]$, none of the $\ge 8$ copies of $\bar{g}_i$ in $\pi(u_i)$ lies in $-D$, so at most $4$ terms of $\pi(u_i)$ belong to $-D$. Summing~\eqref{eq:pairing-Cn} over $x_0 \in D$ gives
		\begin{align*}
			0 = \sum_{x_0 \in D} \big(\mathsf{v}_{x_0}(\pi(S)) - \mathsf{v}_{-x_0}(\pi(S))\big)
			&= \sum_{i=1}^3 \left(\sum_{x_0 \in D} \mathsf{v}_{x_0}(\pi(u_i)) - \sum_{y \in -D} \mathsf{v}_y(\pi(u_i))\right) \\
			&\ge 3(8) - 3(4) = 12 > 0,
		\end{align*}
		a contradiction.
		
		\item Otherwise, after relabeling we have $\bar{g}_2 = -\bar{g}_1$. If $\bar{g}_3 \in \{\bar{g}_1, -\bar{g}_1\}$, we may assume (by swapping $u_1$ and $u_2$ if necessary) that $\bar{g}_3 = \bar{g}_1$. Evaluating~\eqref{eq:pairing-Cn} at $x_0 = \bar{g}_1$ yields
		\[
		0 = \mathsf{v}_{\bar{g}_1}(\pi(S)) - \mathsf{v}_{-\bar{g}_1}(\pi(S)) \ge (8 + 8) - (11 + 2 + 2) = 1 > 0,
		\]
		a contradiction.
		
		\item Finally, if $\bar{g}_2 = -\bar{g}_1$ and $\bar{g}_3 \notin \{\bar{g}_1, -\bar{g}_1\}$ (without loss of generality, $\bar{g}_1 = 1$, $\bar{g}_2 = 4$, and $\bar{g}_3 = 2$ in $\mathbb{Z}/5\mathbb{Z}$), note first that $\mathsf{v}_3(\pi(u_1)) \ne 3$ (since $9(1) + 3(3) \not\equiv 0$ and $8(1) + 3(3) + x \equiv 0 \pmod 5$ implies that $x = 3$ or $x = 0$, impossible as $k_0 = 1$ implies $\mathsf{v}_1 \ge 9$) and $\mathsf{v}_3(\pi(u_2)) \le 3$ (since $8(4) + 4(3) \not\equiv 0 \pmod 5$). Since $\mathsf{v}_3(\pi(S)) = \mathsf{v}_2(\pi(S)) \ge 8$ and $\mathsf{v}_3(\pi(u_3)) \le 2$, we must have $\mathsf{v}_3(\pi(u_1)) = 4$ (so $\pi(u_1) = 1^8 \cdot 3^4$) and $\mathsf{v}_3(\pi(u_2)) + \mathsf{v}_3(\pi(u_3)) \ge 4$ (whence $\mathsf{v}_3(\pi(u_3)) \ge 1$).
		
		Now every inverse pair between $u_2$ and $u_3$ either uses one of the $12 - \mathsf{v}_4(\pi(u_2)) \le 4$ terms of $u_2$ outside $\pi^{-1}(4)$ or pairs a $4$ of $\pi(u_2)$ with a $1$ of $\pi(u_3)$; hence
		\[
		6 = n + 1 = p_{23} \le \big(12 - \mathsf{v}_4(\pi(u_2))\big) + \mathsf{v}_1(\pi(u_3)) \le 4 + \mathsf{v}_1(\pi(u_3)),
		\]
		which implies $\mathsf{v}_1(\pi(u_3)) \ge 2$. Among sequences in $\mathbb{Z}/5\mathbb{Z}$ of length $12$ and sum $0$ satisfying $\mathsf{v}_2 \ge 8$, $\mathsf{v}_3 \ge 1$, and $\mathsf{v}_1 \ge 2$, the only possibility is $\pi(u_3) = 2^8 \cdot 1^2 \cdot 3 \cdot 4$ (since $2^8 \cdot 3 \cdot 1^3$, $2^9 \cdot 3 \cdot 1^2$, and $2^8 \cdot 3^2 \cdot 1^2$ have nonzero sums in $\mathbb{Z}/5\mathbb{Z}$). Thus $\mathsf{v}_3(\pi(u_3)) = 1$ and $\mathsf{v}_1(\pi(u_3)) = 2$. Consequently, $\mathsf{v}_3(\pi(u_2)) \ge 8 - 4 - 1 = 3$, and then $\pi(u_2) = 4^9 \cdot 3^3$ (as $k_0 = 1$ with $\mathsf{v}_4 = 8$ is impossible), which gives $p_{23} \le (12 - 9) + 2 = 5 < 6$, a contradiction.
	\end{itemize}
	
	\medskip
	\noindent\textbf{Case 4:} $n \ge 6$.
		
	
	By Lemma~\ref{lem:inverse-conc}(a), each $\pi(u_i)$ ($i \in [1,3]$) has an element $\bar{g}_i \in \mathbb{Z}/n\mathbb{Z}$ of order $n$ with $\mathsf{v}_{\bar{g}_i}(\pi(u_i)) \ge 2n - 2$ (leaving at most $4$ terms of $\pi(u_i)$ distinct from $\bar{g}_i$). Moreover, $\mathsf{v}_{-\bar{g}_i}(\pi(u_i)) \le 3$ for each $i \in [1,3]$ (since $(2n-2)\bar{g}_i + 4(-\bar{g}_i) = (2n-6)\bar{g}_i \ne 0$ for $n \ge 7$, and $\max\mathsf{L}_{\mathbb{Z}/6\mathbb{Z}}(1^{10} \cdot 5^4) = 5 > 4$), and $\mathsf{v}_{\bar{g}_i}(\pi(u_i)) \le 2n + 1$ (since $\sigma(\pi(u_i)) = 0$ and $n \nmid (2n + 2)$ for $n \ge 6$). Let $D = \{\bar{g}_1, \bar{g}_2, \bar{g}_3\} \subset \mathbb{Z}/n\mathbb{Z}$ be the set of distinct elements among $\bar{g}_1, \bar{g}_2, \bar{g}_3$, and note that $2x_0 \ne 0$ for every $x_0 \in D$. 
	\begin{itemize}
		\item If $\bar{g}_i \ne -\bar{g}_j$ for all $i, j \in [1,3]$, then $D \cap (-D) = \emptyset$. In particular, for each $i \in [1,3]$, none of the $\ge 2n - 2$ copies of $\bar{g}_i$ in $\pi(u_i)$ lies in $-D$, so at most $4$ terms of $\pi(u_i)$ belong to $-D$. Summing~\eqref{eq:pairing-Cn} over $x_0 \in D$ gives
		\begin{align*}
			0 = \sum_{x_0 \in D} \big(\mathsf{v}_{x_0}(\pi(S)) - \mathsf{v}_{-x_0}(\pi(S))\big) &= \sum_{i=1}^3 \left(\sum_{x_0 \in D} \mathsf{v}_{x_0}(\pi(u_i)) - \sum_{y \in -D} \mathsf{v}_y(\pi(u_i))\right) \\
			&\ge 3(2n - 2) - 3(4) = 6n - 18 > 0,
		\end{align*}
		a contradiction.
		
		\item Otherwise, after relabeling we have $\bar{g}_2 = -\bar{g}_1$. If $\bar{g}_3 \in \{\bar{g}_1, -\bar{g}_1\}$, we may assume (by swapping $u_1$ and $u_2$ if necessary) that $\bar{g}_3 = \bar{g}_1$. Evaluating~\eqref{eq:pairing-Cn} at $x_0 = \bar{g}_1$ yields
		\[
		0 = \mathsf{v}_{\bar{g}_1}(\pi(S)) - \mathsf{v}_{-\bar{g}_1}(\pi(S)) \ge 2(2n - 2) - \big((2n + 1) + 3 + 3\big) = 2n - 11 > 0,
		\]
		a contradiction.
		
		\item Finally, if $\bar{g}_2 = -\bar{g}_1$ and $\bar{g}_3 \notin \{\bar{g}_1, -\bar{g}_1\}$, then necessarily $n \ge 7$ (since $\pm 1$ are the only elements of order $6$ in $\mathbb{Z}/6\mathbb{Z}$). As $-\bar{g}_3 \notin D$, evaluating~\eqref{eq:pairing-Cn} at $x_0 = \bar{g}_3$ gives
		\[
		0 = \mathsf{v}_{\bar{g}_3}(\pi(S)) - \mathsf{v}_{-\bar{g}_3}(\pi(S)) \ge (2n - 2) - (4 + 4 + 3) = 2n - 13 > 0,
		\]
		again a contradiction.
	\end{itemize}
	This contradiction completes the proof.
\end{proof}

Next result shows that the upper bound in \eqref{eq:general-bounds} is not attained for $r \ge 3$ and $n$ sufficiently large, similar to the cases $r \in \{1,2\}$. 

\begin{theorem} \label{thm:rho3-general-r-large}
	Let $r \ge 3$ and $N(r) = 2^{r+4} + 2(r+1)^2$. Let $H$ be a Krull monoid with class group $G = C_2^{r} \oplus C_{2n}$ with $n \ge N(r)$ such that every class contains a prime divisor. Then
	\[
	\rho_3(H) < \mathsf{D}(G) + \Big\lfloor \frac{\mathsf{D}(G)}{2} \Big\rfloor.
	\]
\end{theorem}

\begin{proof}
	Again, it suffices to consider $\rho_3(G)$.
	
	By Proposition~\ref{prop:D(G)=D*(G)}(a,i), as $n \ge 2^{r+4} + 2(r+1)^2 > \lceil \frac{3r+2}{r+2}(2^{r+1} - 1) \rceil - r + 1$), we have
	\[
	2n + r = \mathsf{D}^*(G) \le \mathsf{D}(G) \le 2n + r^2.
	\]
	Suppose to the contrary that $\rho_3(G) = \mathsf{D}(G) + \lfloor \mathsf{D}(G)/2 \rfloor$, so there exist atoms $u_1, u_2, u_3, v_1, \dots, v_m \in \mathcal{A}(G)$ with $m = \mathsf{D}(G) + \lfloor \mathsf{D}(G)/2 \rfloor$ such that
	\[
	S := u_1 u_2 u_3 = v_1 \cdots v_m.
	\]
	If $s$ of the atoms $v_1, \dots, v_m$ equal $0$, then $s$ of the atoms $u_1, u_2, u_3$ also equal $0$, leaving $(3 - s)\mathsf{D}(G) \ge 2(m - s) \ge 3\mathsf{D}(G) - 1 - 2s$, i.e., $s(\mathsf{D}(G) - 2) \le 1$. Since $\mathsf{D}(G) \ge 2n + r \ge 323$, this forces $s = 0$. Hence $|v_j| \ge 2$ for every $j \in [1, m]$, whence $|S| \ge 2m \ge 3\mathsf{D}(G) - 1$. As $|u_i| \le \mathsf{D}(G)$ for all $i \in [1, 3]$, we obtain $|u_i| \ge \mathsf{D}(G) - 1 \ge 2n + r - 1$ for every $i \in [1, 3]$, and all atoms $v_j$ have length $2$ except for at most one atom of length $3$. Thus we may write
	\[
	S = V_0^* \cdot \prod_{j=1}^M g_j(-g_j) \qquad (g_j \in G \setminus \{0\}),
	\]
	where $V_0^*$ is either trivial or a single atom of length $3$.
	
	Let $\pi \colon G \to G/G[2] \cong \mathbb{Z}/n\mathbb{Z}$ be the canonical projection. By Corollary~\ref{cor:pairing-criterion}(b) (since $|V_0^*| \le 3$), for every $x_0 \in \mathbb{Z}/n\mathbb{Z}$ with $2x_0 \ne 0$ we have
	\begin{equation} \label{eq:general-r-bound}
		\Big|\mathsf{v}_{x_0}(\pi(S)) - \mathsf{v}_{-x_0}(\pi(S))\Big| \le 3.
	\end{equation}
	Since $n \ge N(r) \ge 2^{r+2} - r - 1$, Lemma~\ref{lem:inverse-conc}(b) applies to $u_1, u_2, u_3$ and yields elements $\bar{g}_1, \bar{g}_2, \bar{g}_3 \in \mathbb{Z}/n\mathbb{Z}$ of order $n$ (so $2\bar{g}_i \ne 0$) with $\mathsf{v}_{\bar{g}_i}(\pi(u_i)) \ge 2n - c_r$, where $c_r = 2^{r+3} - 2r - 6$. Since $|u_i| \le \mathsf{D}(G) \le 2n + r^2$, each $\pi(u_i)$ has at most $C_r := c_r + r^2$ terms distinct from $\bar{g}_i$. Let $D = \{\bar{g}_1, \bar{g}_2, \bar{g}_3\} \subset \mathbb{Z}/n\mathbb{Z}$ be the set of distinct elements among $\bar{g}_1, \bar{g}_2, \bar{g}_3$.
	\begin{enumerate}
		\item If $\bar{g}_i \ne -\bar{g}_j$ for all $i, j \in [1,3]$, then $D \cap (-D) = \emptyset$. Summing over $x_0 \in D$ gives
		\[
		\sum_{x_0 \in D} \Big(\mathsf{v}_{x_0}(\pi(S)) - \mathsf{v}_{-x_0}(\pi(S))\Big) \ge 3(2n - c_r) - 3C_r = 6n - 6c_r - 3r^2 > 9,
		\]
		contradicting~\eqref{eq:general-r-bound} (which bounds the sum of at most $3$ terms by $9$).
		
		\item If $\bar{g}_2 = -\bar{g}_1$ and $\bar{g}_3 \in \{\bar{g}_1, -\bar{g}_1\}$ (without loss of generality, $\bar{g}_3 = \bar{g}_1$), taking $x_0 = \bar{g}_1$ gives
		\[
		\mathsf{v}_{\bar{g}_1}(\pi(S)) - \mathsf{v}_{-\bar{g}_1}(\pi(S)) \ge 2(2n - c_r) - \big((2n + r^2) + 2C_r\big) = 2n - 4c_r - 3r^2 > 3,
		\]
		contradicting~\eqref{eq:general-r-bound}.
		
		\item If $\bar{g}_2 = -\bar{g}_1$ and $\bar{g}_3 \notin \{\bar{g}_1, -\bar{g}_1\}$, taking $x_0 = \bar{g}_3$ (so $-\bar{g}_3 \notin D$) gives
		\[
		\mathsf{v}_{\bar{g}_3}(\pi(S)) - \mathsf{v}_{-\bar{g}_3}(\pi(S)) \ge (2n - c_r) - 3C_r = 2n - 4c_r - 3r^2 > 3,
		\]
		contradicting~\eqref{eq:general-r-bound}.
	\end{enumerate}
	(All three strict inequalities hold since $2c_r + \frac{3}{2}r^2 + \frac{3}{2} = 2^{r+4} + \frac{3}{2}(r+1)^2 - 7r - 12 < 2^{r+4} + 2(r+1)^2 = N(r) \le n$.) This contradiction completes the proof.
\end{proof}

\begin{remark} \label{rem:r4-sharpening}
	We believe that the same strict bound may hold for smaller values of $n$ as well; however, we have not pursued any optimization of the threshold $n\geq N(r)$.
	
	For instance, if $r = 3$, then Theorem~\ref{thm:rho3-general-r-large} gives $N(3) = 2^7 + 2(4)^2 = 160$ using the general bound $\mathsf{D}(G) \le 2n + r^2 = 2n + 9$. However, by Proposition~\ref{prop:D(G)=D*(G)}(a), we have the exact value $\mathsf{D}(C_2^3 \oplus C_{2n}) = 2n + 3$, so $r^2$ may be replaced throughout the proof above by $3$. Since $c_3 = 52$, this lowers $C_3$ to $52 + 3 = 55$, and the threshold condition $n > 2c_3 + \frac{3}{2}d_3 + \frac{3}{2} = 110$ (together with $n \ge 2^5 - 4 = 28$ in Lemma~\ref{lem:inverse-conc}(b) and $\mathsf{D}(G) = 2n + 3 \ge 225$) sharpens the bound in Theorem~\ref{thm:rho3-general-r-large} for $r = 3$ to every $n \ge 111$.
\end{remark}

\section{A counterexample for Conjecture \ref{conj:rho}}\label{sec:conjrho}

In this section, we show that Conjecture~\ref{conj:rho} is false in general, although it has been proven for groups for which ${\sf D}(G) = {\sf D}^*(G)$. To this end, we consider the group described in Lemma~\ref{lem:inverse-r5-nodd} and combine its properties with the character-sum method developed in the previous two sections. This allows us to construct a counterexample to the conjecture and establish that the proposed statement does not hold in full generality. It is worth mentioning that this conjecture also does not hold in general in the non-abelian setting; see \cite[Theorem~5.5]{OhZhong2020} and \cite[Theorem~5.5]{AvelarBrocheroRibas2025}.

\begin{theorem} \label{thm:C24-C2n-large}
	Let $H$ be a Krull monoid with class group $G = C_2^4 \oplus C_{2n}$ with $n \ge 93$ odd such that every class contains a prime divisor. Then
	$$\rho_{2k+1}(H) < k\,\mathsf{D}(G) + \left\lfloor \frac{\mathsf{D}(G)}{2} \right\rfloor = k(2n + 5) + (n + 2)$$
	for every $k \in \mathbb{N}$. In particular, Conjecture \ref{conj:rho} is false in general.
\end{theorem}

\begin{proof}
	Let $n \ge 93$ be odd. By Proposition~\ref{prop:D(G)=D*(G)}, $\mathsf{D}(G) = {\sf D}^*(G) + 1 = 2n + 5$, so $\lfloor \mathsf{D}(G)/2 \rfloor = n + 2$ and $\rho_{2k+1}(G) \le k(2n+5) + n + 2$ by~\eqref{eq:general-bounds}. Suppose to the contrary that equality holds for some $k \in \mathbb{N}$, and let 
	\[
	S := u_1 \cdots u_{2k+1} = v_1 \cdots v_m \qquad \big(\text{with } m = k(2n + 5) + n + 2\big)
	\]
	for some $u_1, \dots, u_{2k+1}, v_1, \dots, v_m \in \mathcal{A}(G)$. If $s$ of the atoms $v_1, \dots, v_m$ equal $0$, then $s$ of the atoms $u_1, \dots, u_{2k+1}$ also equal $0$, leaving $(2k + 1 - s)(2n + 5) \ge 2(m - s) = (2k + 1)(2n + 5) - 1 - 2s$, i.e., $s(2n + 3) \le 1$, which implies $s = 0$. Thus $|v_j| \ge 2$ for every $j \in [1, m]$, whence $|S| \ge 2m = (2k+1)(2n+5) - 1$. Since $|u_i| \le 2n + 5$ for all $i \in [1, 2k+1]$, only two cases can occur:
	\begin{itemize}
		\item \textbf{Form~1:} $|u_1| = \dots = |u_{2k+1}| = 2n + 5$, and $S = V_3 \cdot \prod_{j=1}^{m-1} g_j(-g_j)$, where $V_3 \in \mathcal{A}(G)$ has length $|V_3| = 3$ and $g_j \in G \setminus \{0\}$.
		\item \textbf{Form~2:} $2k$ of the atoms (say $u_1, \dots, u_{2k}$) have length $2n + 5$, one atom (say $u_{2k+1}$) has length $|u_{2k+1}| = 2n + 4$, and $S = \prod_{j=1}^{m} g_j(-g_j)$ with $g_j \in G \setminus \{0\}$.
	\end{itemize}
	Set $N = 2k + 1$ in Form~1 and $N = 2k$ in Form~2, and let $\pi \colon G \to G/G[2] \cong \mathbb{Z}/n\mathbb{Z}$ be the canonical projection.
	
	By Lemma \ref{lem:inverse-r5-nodd} (since $n \ge 93 > 70$ is odd), every atom $u_i$ ($i \in [1, N]$) of length $2n + 5$ has the form $u_i = a_i^{2n-3} U_i B_i$ for some basis $\{e_{i,1}, e_{i,2}, e_{i,3}, e_{i,4}, a_i\}$ of $G$ with $\operatorname{ord}(e_{i,t}) = 2$ and $\operatorname{ord}(a_i) = 2n$, where
	\begin{align*}
		U_i &= \prod_{t=1}^3 \Big(e_{i,t} + \frac{n+1}{2}a_i\Big)\Big(e_{i,1} + e_{i,2} + e_{i,3} + \frac{n-1}{2}a_i\Big), \\
		B_i &= \prod_{t=1}^3 \Big(e_{i,t} + e_{i,4} + \frac{n+1}{2}a_i\Big)\Big(e_{i,1} + e_{i,2} + e_{i,3} + e_{i,4} + \frac{n+1}{2}a_i\Big).
	\end{align*}
	Setting $\bar{a}_i = \pi(a_i) \in (\mathbb{Z}/n\mathbb{Z})^\times$ and noting that $\frac{n-1}{2} \equiv -\frac{n+1}{2} \pmod n$, we obtain
	\[
	\pi(u_i) = \bar{a}_i^{2n-3} \cdot \left(\frac{n+1}{2}\bar{a}_i\right)^7 \cdot \left(-\frac{n+1}{2}\bar{a}_i\right) \qquad \text{for every } i \in [1, N].
	\]
	Since $n$ is odd, $2x \ne 0$ for all $x \in (\mathbb{Z}/n\mathbb{Z}) \setminus \{0\}$. Fix a set of representatives $R \subset (\mathbb{Z}/n\mathbb{Z}) \setminus \{0\}$ such that $(\mathbb{Z}/n\mathbb{Z}) \setminus \{0\} = R \sqcup (-R)$, where $\sqcup$ denotes a disjoint union. Since $\gcd(\frac{n+1}{2}, n) = 1$, the map $\tau \colon R \to R$ sending $x \in R$ to the unique representative of $\{\pm \frac{n+1}{2}x\}$ in $R$ is a bijection, satisfying $\frac{n+1}{2}x = \sigma(x)\tau(x)$ for some $\sigma(x) \in \{+1, -1\}$. For each $x \in R$, define
	\[
	m_x = \#\{i \in [1, N] \mid \bar{a}_i = x\} - \#\{i \in [1, N] \mid \bar{a}_i = -x\} \in \mathbb{Z}.
	\]
	Then, for every $y \in R$,
	\[
	\sum_{i=1}^N \big(\mathsf{v}_y(\pi(u_i)) - \mathsf{v}_{-y}(\pi(u_i))\big) = (2n - 3)m_y + 6\sigma(\tau^{-1}(y))\,m_{\tau^{-1}(y)}.
	\]
	
	In \textbf{Form~1} ($N = 2k + 1$), Corollary~\ref{cor:pairing-criterion}(b) gives, for every $y \in R$,
	\[
	(2n - 3)m_y + 6\sigma(\tau^{-1}(y))\,m_{\tau^{-1}(y)} = \mathsf{v}_y(\pi(V_3)) - \mathsf{v}_{-y}(\pi(V_3)).
	\]
	Taking absolute values and summing over $y \in R$ (using that $\tau^{-1}$ is a bijection on $R$) yields
	\[
	(2n - 3)\sum_{y \in R} |m_y| \le \sum_{y \in R} \Big|\mathsf{v}_y(\pi(V_3)) - \mathsf{v}_{-y}(\pi(V_3))\Big| + 6\sum_{y \in R} |m_y| \le |V_3| + 6\sum_{y \in R} |m_y|,
	\]
	so $(2n - 9)\sum_{y \in R} |m_y| \le 3$. Since $n \ge 93$, we have $2n - 9 > 3$, which implies $m_y = 0$ for all $y \in R$. This contradicts $\sum_{y \in R} m_y \equiv N = 2k + 1 \equiv 1 \pmod 2$.
	
	In \textbf{Form~2} ($N = 2k$), Corollary~\ref{cor:pairing-criterion}(b) gives, for every $y \in R$,
	\[
	(2n - 3)m_y + 6\sigma(\tau^{-1}(y))\,m_{\tau^{-1}(y)} + \Big(\mathsf{v}_y(\pi(u_{2k+1})) - \mathsf{v}_{-y}(\pi(u_{2k+1}))\Big) = 0.
	\]
	Taking absolute values and summing over $y \in R$ as above yields
	\[
	(2n - 9)\sum_{y \in R} |m_y| \le \sum_{y \in R} \Big|\mathsf{v}_y(\pi(u_{2k+1})) - \mathsf{v}_{-y}(\pi(u_{2k+1}))\Big| \le |u_{2k+1}| = 2n + 4.
	\]
	Since $n \ge 93$, we have $2n + 4 < 2(2n - 9)$, so $\sum_{y \in R} |m_y| \le 1$. Since $\sum_{y \in R} |m_y| \equiv \sum_{y \in R} m_y \equiv 2k \equiv 0 \pmod 2$, it follows that $m_y = 0$ for all $y \in R$, and hence
	\begin{equation} \label{eq:u0-balanced}
		\mathsf{v}_y(\pi(u_{2k+1})) = \mathsf{v}_{-y}(\pi(u_{2k+1})) \qquad \text{for every } y \in R.
	\end{equation}
	
	To contradict~\eqref{eq:u0-balanced}, we apply the $2G$-augmentation argument from the proof of Lemma~\ref{lem:inverse-conc}(b) to $u_{2k+1} \in \mathcal{A}(G)$ ($|u_{2k+1}| = 2n + 4$). Here $2G = \{2x \mid x \in G\} \cong \mathbb{Z}/n\mathbb{Z}$ and $G/2G \cong C_2^5$ has $31$ proper cosets. Set $y_0 = |(u_{2k+1})_{2G}|$ and partition $u_{2k+1} (u_{2k+1})_{2G}^{-1}$ into $\ell$ pairs $P_1, \dots, P_\ell$ within proper $2G$-cosets and $m'$ minimal $2G$-blocks $B_1, \dots, B_{m'}$ of length $\ge 3$ using at most one term from each proper $2G$-coset, so $t := \sum_{i=1}^{m'} |B_i|$ satisfies $3m' \le t \le 31$ (hence $t - 2m' \le 29$ and $t - m' \le 30$). Then
	\[
	\beta := (u_{2k+1})_{2G} \cdot \prod_{j=1}^{\ell} \sigma(P_j) \cdot \prod_{i=1}^{m'} \sigma(B_i) \in \mathcal{A}(2G)
	\]
	has $2|\beta| = |u_{2k+1}| + y_0 - (t - 2m') \ge (2n + 4) + y_0 - 29 = 2n + y_0 - 25$, so $|\beta| \ge n - 12 \ge \lfloor n/2 \rfloor + 2$. Since $\beta$ has index $1$ relative to a generator $g \in 2G$ of order $n$, writing each $x \mid \beta$ as $k_x g$ ($k_x \in [1, n-1]$), we have $\mathsf{v}_g(\beta) \ge 2|\beta| - n \ge n + y_0 - 25$, at most $n - |\beta| \le 12$ terms of $\beta$ distinct from $g$, and $k_x \le n - |\beta| + 1 \le 13$ for every $x \mid \beta$.
	
	Let $\ell_g$ be the number of pairs $P_j$ with $\sigma(P_j) = g$. Then
	\[
	\ell_g \ge \mathsf{v}_g(\beta) - y_0 - m' \ge |u_{2k+1}| - n - (t - m') \ge (2n + 4) - n - 30 = n - 26 \ge 67 > 31.
	\]
	If a proper $2G$-coset $U'$ contains at least two pairs $P_1 = u'_1 u'_2$ and $P_2 = u'_3 u'_4$ summing to $g$, then re-pairing them as $P_1' = u'_1 u'_3$ and $P_2' = u'_2 u'_4$ produces $\beta' = \beta g^{-2}\sigma(P_1')\sigma(P_2') \in \mathcal{A}(2G)$ of length $|\beta'| = |\beta| \ge n - 12$. Since $\beta'$ has index $1$ relative to a generator $g' \in 2G$, with at most $n - |\beta'| \le 12$ terms distinct from $g'$ and since $\mathsf{v}_g(\beta') \ge \mathsf{v}_g(\beta) - 2 \ge n - 27 \ge 66 > 12$, we have $g' = g$, and the index-$1$ property forces $k_{\sigma(P_1')} + k_{\sigma(P_2')} = 2$, so $\sigma(P_1') = \sigma(P_2') = g$. Hence $u'_2 = u'_3$ and $u'_1 = u'_4$, and the same argument applied to $\{u'_1 u'_4, u'_2 u'_3\}$ gives $2u'_1 = 2u'_2 = 2u'_3 = 2u'_4 = g$. Pick $a_0 \in G$ with $2a_0 = g$ (so $\bar{a}_0 := \pi(a_0) \in \mathbb{Z}/n\mathbb{Z}$ has order $n$). Every $u \in G$ with $2u = g = 2a_0$ satisfies $\pi(u) = \bar{a}_0$. Since at most $30$ proper $2G$-cosets can contain a single pair summing to $g$, at least $\ell_g - 30 \ge n - 56$ pairs have both terms projecting to $\bar{a}_0$, whence
	\[
	\mathsf{v}_{\bar{a}_0}(\pi(u_{2k+1})) \ge 2(n - 56) = 2n - 112.
	\]
	
	On the other hand, we bound $\mathsf{v}_{-\bar{a}_0}(\pi(u_{2k+1}))$:
	\begin{itemize}
		\item No term $x \in (u_{2k+1})_{2G}$ projects to $-\bar{a}_0$, because $\pi(x) = 2k_x \bar{a}_0 = -\bar{a}_0$ forces $2k_x \equiv -1 \pmod n$, i.e., $k_x = \frac{n-1}{2} \ge 46 > 13$, impossible.
		\item In each of the at most $30$ single pairs $P_j = u_1 u_2$ summing to $g$, at most one term projects to $-\bar{a}_0$ (since $\pi(u_1) = -\bar{a}_0$ implies $\pi(u_2) = 2\bar{a}_0 + \bar{a}_0 = 3\bar{a}_0 \ne -\bar{a}_0$).
		\item There are at most $n - |\beta| \le 12$ pairs $P_j = u_1 u_2$ with $\sigma(P_j) \ne g$, and each contributes at most one copy of $-\bar{a}_0$ (otherwise $\pi(\sigma(P_j)) = -2\bar{a}_0 = \pi(-g)$ would force $\sigma(P_j) = -g = (n-1)g$, contradicting $k_{\sigma(P_j)} \le 13$).
		\item The long blocks $B_1, \dots, B_{m'}$ contain $t \le 31$ terms in total.
	\end{itemize}
	Consequently, $\mathsf{v}_{-\bar{a}_0}(\pi(u_{2k+1})) \le 0 + 30 + 12 + 31 = 73$. Since $n \ge 93$, we obtain 
	$$\mathsf{v}_{\bar{a}_0}(\pi(u_{2k+1})) \ge 2n - 112 \ge 74 > 73 \ge \mathsf{v}_{-\bar{a}_0}(\pi(u_{2k+1})),$$ 
	contradicting~\eqref{eq:u0-balanced}.
\end{proof}

\section{Concluding remarks and open questions} \label{sec:remarks}

For a non-cyclic finite abelian group $G$ satisfying $\mathsf{D}(G) = \mathsf{D}^*(G)$, let $k^*(G) \in \mathbb{N}$ denote the minimal threshold such that
\[
\rho_{2k+1}(G) = k\,\mathsf{D}(G) + \Big\lfloor \frac{\mathsf{D}(G)}{2} \Big\rfloor \qquad \text{for every } k \ge k^*.
\]
For $G = C_2^{r} \oplus C_{2n}$ with $n \ge 2$ and $\mathsf{D}(G) = \mathsf{D}^*(G)$, our results show that $k^*(G) = 1$ when $n = 2$ for all $r \ge 1$. It is known that $k^*(G) \le 2n - 2$ for $n \ge 3$ (see \cite{Sh-Fa-Li26}). 
This gives rise to several natural questions, including:
\begin{enumerate}
	\item Determine the exact value (or asymptotic order) of $k^*(C_2^r \oplus C_{2n})$ as a function of $n$. In particular, is $k^*(C_2^r \oplus C_{2n})$ linear in $n$?
	\item Is it true that equality $\rho_{2k+1}(G) = k\,\mathsf{D}(G) + \lfloor \mathsf{D}(G)/2 \rfloor$ holds for sufficiently large $k$ if and only if ${\sf D}(G) = {\sf D}^*(G)$?
\end{enumerate}


\providecommand{\bysame}{\leavevmode\hbox to3em{\hrulefill}\thinspace}
\providecommand{\MR}{\relax\ifhmode\unskip\space\fi MR }
\providecommand{\MRhref}[2]{%
  \href{http://www.ams.org/mathscinet-getitem?mr=#1}{#2}
}
\providecommand{\href}[2]{#2}

\section*{Acknowledgements}

This paper was initiated while S. Ribas was a postdoctoral researcher at the Algebra and Number Theory Research Group at the University of Graz in 2023. Some of the combinatorial constructions were completed later with the assistance of AI. He gratefully acknowledges the hospitality of the group.

S. Ribas was partially supported by FAPEMIG grants RED-00133-21 
and APQ-04712-25, and CNPq grant 420721/2025-8.

\section*{Declaration of the use of AI}

The authors used Google AI Studio during the preparation of this manuscript to assist in constructing small examples of sequences and in organizing and editing the language of the manuscript. The authors take full responsibility for all mathematical statements, proofs, references, and the final text.

\end{document}